\documentclass[12pt]{amsart}
\usepackage{amsmath,amssymb,txfonts}
\numberwithin{equation}{section}
\usepackage{amssymb}
\usepackage{amsxtra}
\usepackage{amsthm, color}
\usepackage{txfonts}
\usepackage{graphicx}
\usepackage{times}

\usepackage{hyperref}
\allowdisplaybreaks
\usepackage{color}
\usepackage{xcolor}
\usepackage{pgf,tikz,pgfplots}
\usepackage{mathrsfs}
\usetikzlibrary{arrows}

\hypersetup{
        colorlinks   = true,
        citecolor    = blue,
        linkcolor    = blue,
        urlcolor     = blue
}

\makeatletter
\@namedef{subjclassname@1991}{Subject}
\@namedef{subjclassname@2000}{Subject}
\@namedef{subjclassname@2010}{Subject}
\@namedef{subjclassname@2020}{{\rm 2020} Mathematics Subject Classification}
\makeatother

\def\rr{{\mathbb R}}
\def\rn{{{\rr}^n}}

\def\nn{{\mathbb N}}
\def\zz{{\mathbb Z}}

\def\cd{{\mathcal D}}

\def\cs{{\mathcal S}}

\def\supp{{\mathop\mathrm{\,supp\,}}}

\def\BMO{{\mathop\mathrm{\,BMO\,}}}

\def\ls{\lesssim}

\def\gfz{\genfrac{}{}{0pt}{}}

\def\dsum{\displaystyle\sum}

\def\dfrac{\displaystyle\frac}
\def\dsup{\displaystyle\sup}

\def\r{\right}
\def\lf{\left}
\def\gfz{\genfrac{}{}{0pt}{}}

\def\Xint#1{\mathchoice
{\XXint\displaystyle\textstyle{#1}}%
{\XXint\textstyle\scriptstyle{#1}}%
{\XXint\scriptstyle\scriptscriptstyle{#1}}%
{\XXint\scriptscriptstyle\scriptscriptstyle{#1}}%
\!\int}
\def\XXint#1#2#3{{\setbox0=\hbox{$#1{#2#3}{\int}$ }
\vcenter{\hbox{$#2#3$ }}\kern-.6\wd0}}

\def\dashint{\Xint-}
\def\fint{\dashint}

      \newcommand{\lt}[1]{[ {#1}] \lower.3ex\hbox{$_{t}$}}

\date{\today}

\newtheorem{theorem}{Theorem}[section]
\newtheorem{definition}[theorem]{Definition}

\newtheorem{remark}[theorem]{Remark}
\newtheorem{corollary}[theorem]{Corollary}
\newtheorem{proposition}[theorem]{Proposition}
\newtheorem{lemma}[theorem]{Lemma}

\begin{document}
\title[Optimal bilinear decomposition]
{Optimal bilinear decomposition of $H^{\varphi}(\rn)\times \mathrm{BMO}_{\varphi}(\rn)$ with critical upper type index $I(\varphi)=1$}
	
\author{Zixing Zhuang}
\address{School of Mathematics and Statistics,
                       Fuzhou University,
                       Fuzhou, Fujian 350108, People's Republic of China}
\email{Zhuangzxmath@126.com}

\author{Chenglong Fang$^\ast$}
\address{School of Mathematics and Statistics,
                       Fuzhou University,
                       Fuzhou, Fujian 350108, People's Republic of China}
\email{clfang@fzu.edu.cn}

\thanks{Chenglong Fang is supported by the National Natural Science Foundation of China (\# 12501119) and the Fujian Provincial Natural Science Foundation Young Scientist Innovation Project (\# 2025J08035).}

\thanks{$^\ast$ Corresponding author}

	\date{}
		
	


\begin{abstract}
Let $\varphi$ be a growth function with critical upper type index $I(\varphi)=1$ and $n/(n+1)<i(\varphi)\leq 1$. For $f\in H^\varphi(\rn)$ and $g\in\mathrm{BMO}_\varphi(\rn)$, we write the distributional product as $f\times g=S(f,g)+T(f,g)$, where $S$ and $T$ are bounded bilinear operators with values in $L^1(\rn)$ and $H^\Phi(\rn)$, respectively. Here $H^\Phi(\mathbb{R}^n)$ is a certain Hardy-type space. The bilinear decomposition is optimal in the sense that every quasi-normed space $\mathcal Y$ continuously embedded in $H^\Phi(\mathbb{R}^n)$ and adapted to this decomposition necessarily satisfies $L^\infty(\mathbb{R}^n)\cap\mathcal Y^*=L^\infty(\mathbb{R}^n)\cap[H^\Phi(\mathbb{R}^n)]^*.$
As an application, we use this decomposition to obtain an endpoint div-curl estimate in the Musielak-Orlicz Hardy space $H^\Phi(\mathbb R^n)$ at the critical upper type index $I(\varphi)=1$.
\end{abstract}

\maketitle

%

\section{Introduction}
The bilinear decomposition theory has close ties with nonlinear elasticity \cite{B77, M90, S88, Z90} and geometric function theory \cite{AIKM00, IM01}.
The problem of bilinear decompositions on $H^1(\rn)$ and its dual space $\mathrm{BMO}(\rn)$ originates from the bilinear decomposition conjecture stated in \cite[Conjecture~1.7]{BIJZ07}.
In 2012, Bonami, Grellier and Ky affirmatively resolved this conjecture by establishing the following optimal bilinear decomposition for $H^1(\rn)$ and $\mathrm{BMO}(\rn)$ in \cite{BGK12}:
\begin{align}\label{BJK-2012-A}
H^{1}(\rn)\times\BMO(\rn)\to L^{1}(\mathbb{R}^{n})+H^{\log}(\rn),
\end{align}
where $H^{\log}(\rn)$ is the Musielak-Orlicz-Hardy space associated with the Musielak-Orlicz function
\begin{align*}
\theta(x,t)= \frac{t}{\log(e+|x|)+\log(e+t)}\quad \text{for all}\ x\in\rn \ \text{and}\ t\in(0,\infty).
\end{align*}
Here the optimality means that  any $\mathcal{Y}\subset H^{\log}(\mathbb{R}^n)$ associated with this bilinear decomposition should satisfy
$L^\infty(\mathbb{R}^{n})\cap \mathcal{Y}^{\ast}=L^\infty(\mathbb{R}^{n})\cap(H^{\log}(\mathbb{R}^{n}))^{\ast}.$
A nontrivial generalization of $H^1(\rn)\times \mathrm{BMO}(\rn)$ is due to Bonami, Cao, Ky, Liu, Yang and Yuan \cite{BCKLYY19}, who established, for any $p\in(0,1)$, a bilinear decomposition for the Hardy space $H^{p}(\rn)$ and its dual, the Campanato space $\mathfrak{C}_{1/p-1}(\mathbb{R}^{n})$: there exist bounded bilinear operators
\begin{align*}
S:\ H^{p}(\rn)\times\mathfrak{C}_{1/p-1}(\mathbb{R}^{n}) \to L^{1}(\mathbb{R}^{n})
\end{align*}
and
\begin{align*}
T: \ H^{p}(\rn)\times\mathfrak{C}_{1/p-1}(\mathbb{R}^{n})\to H^{\Phi_{p}}(\rn)
\end{align*}
such that
\begin{align*}
f\times g=S(f,\,g)+T(f,g),
\end{align*}
where $H^{\Phi_{p}}(\rn)$ is a specified Musielak-Orlicz-Hardy space with
\begin{align*}
\Phi_{p}(x, t)=
\begin{cases}
\dfrac{t}{1+[t(1+|x|)^{n}]^{1-p}} &\text{as}\ \ n(1/p-1)\notin\nn;\vspace{0.1cm}\\
\dfrac{t}{1+[t(1+|x|)^{n}]^{1-p}[\log(e+|x|)]^{p}}  &\text{as}\ \ n(1/p-1)\in\nn.
\end{cases}
\end{align*}
The sharpness of this bilinear decomposition relies on the theory of pointwise multipliers of the Campanato space $\mathfrak{C}_{1/p-1}(\mathbb{R}^{n})$ (see \cite{BLYY, BCKLYY19}).
Fu, Yang and Liang \cite{FYL17} developed the bilinear decomposition theory in the setting of spaces of homogeneous type for $H^1\times \mathrm{BMO}$, while Liu, Yang and Yuan \cite{LYY18} extended this theory to products of $H^p$ and its dual space (the Lipschitz space),
when $p$ is close to $1$ from below. In 2021, the bilinear decomposition theory for products of local Hardy spaces and their dual spaces was obtained by Yang, Yuan and Zhang \cite{YYZ21}.
For more studies on bilinear decompositions, we refer the readers to \cite{BF10, CKY18, FY17, FY18, FCY17, K14-1}.

A sharp bilinear decomposition for the Orlicz-Hardy space $H^{\varphi}(\rn)$ and its dual $\mathfrak{L}_{\varphi}(\rn)$ is established in \cite{F-L2024}. More precisely, for growth functions $\varphi$ satisfying $0<I(\varphi)<1$ and \cite[(1.11)]{F-L2024}, where $I(\varphi)$ denotes the critical upper type index of $\varphi$, \cite{F-L2024} establishes the decomposition
\begin{align}\label{Phi-5}
H^{\varphi}(\rn)\times\mathfrak{L}_{\varphi}(\rn)\to L^{1}(\mathbb{R}^{n})+H^{\Phi}(\rn),
\end{align}
where $H^{\Phi}(\rn)$ is a particular Musielak-Orlicz-Hardy space with $\Phi$ as in \cite[Definition~1.7]{F-L2024}, reducing to \eqref{eq1.10} when $m(\varphi)=0$. For the corresponding discussion of optimality, see \cite[Theorem 1.8 and Remark 1.11(i)]{F-L2024}.
Note that \cite[Remark~1.11]{F-L2024} left open the question of whether the bilinear decomposition \eqref{Phi-5} holds at the endpoint
$I(\varphi)=1$ without the additional condition that the following estimate holds uniformly for all $x\in\rn$ and $r>0$
 \begin{align}\label{eq1.12}
\int^{2}_{\min\{1, \,r\}}\frac{\|{\mathbf 1}_{B(0,\, t)}\|_{L^{\varphi}(\rn)}}{t^{n}}\,\frac{dt}{t}
\ls \int^{\max\{r,\, e+|x|\}}_{1} \frac{\|{\mathbf 1}_{B(0,\, t)}\|_{L^{\varphi}(\rn)}}{t^{n}}\,\frac{dt}{t}.
\end{align}
Fang and Liu \cite[Remark~1.11]{F-L2024} showed that \eqref{Phi-5} holds under the additional condition \eqref{eq1.12}.
However, it is worth noting that in the case
$I(\varphi)=1$, the two typical examples 
$$\varphi(t)=t$$ and  $$\varphi(t)=\frac{t}{[\log(e+t)]^\beta}\quad \text{for all}\ t>0\ \text{and}\ \beta\in(0,1]$$
do not satisfy \eqref{eq1.12}, hence the condition \eqref{eq1.12} is unreasonable. This naturally raises the question: if the condition \eqref{eq1.12} is not imposed, does our \eqref{Phi-5} still hold?

This paper gives an affirmative answer to this question. We prove that \eqref{Phi-5} holds without \eqref{eq1.12} whenever $I(\varphi)=1$ and $i(\varphi)>n/(n+1)$. To address this problem, we establish the following key H\"older-type inequality in Proposition \ref{Pro-3.7}:
$$\|fg\|_{L^{\Phi}(\rn)}
\leq C\|f\|_{L^{\varphi}(\rn)} \|g\|_{\mathrm{BMO}_{\varphi}^{+}(\rn)}.$$ Proposition \ref{Pro-3.7} replaces the last step of \cite[(3.25)]{F-L2024} in the estimate for the paraproduct $\Pi_2$.
The proof of this inequality relies on the precise estimate for
$$\Phi(x,cb(\rho)v)$$
established in Lemma~\ref{lemma-S-Y-1}.
To state the main theorem, we first recall some notions.
We first show the definition of Musielak-Orlicz-Hardy space from \cite{Ky-2014}.

\begin{definition}
\begin{enumerate}
\item[(i)]A non-decreasing function $\varphi: [0,\infty)\rightarrow [0,\infty)$ is called an Orlicz function if it satisfies: $\varphi(t)>0$ for any $t\in(0,\infty)$, $\varphi(0)=0$ and $\lim_{t\to\infty}\varphi(t)=\infty$.
\item[(ii)]A function
$\varphi:\mathbb R^n\times[0,\infty)\to[0,\infty)$ is called a
Musielak-Orlicz function if $\varphi(x,\cdot)$ is an
Orlicz function for every $x\in\mathbb R^n$ and
$\varphi(\cdot,t)$ is Lebesgue measurable for every $t\geq 0$.
\end{enumerate}
\end{definition}

\begin{definition}
Let $\varphi: \rn\times [0,\infty)\rightarrow [0,\infty)$ be a Musielak-Orlicz function.
\begin{enumerate}
\item[(i)]The function $\varphi$ is of uniformly lower type $p\in [0,\infty)$ if there exists a positive constant $C_p\in (1,\infty)$ such that
$$\varphi(x, st)\leq C_p s^{p}\varphi(x,t)\quad\text{for any}\,x\in\rn, t\in(0,\infty)\ \text{and}\ s\in(0,1].$$
The function $\varphi$ is of uniformly upper type $q\in [0,\infty)$ if there exists a positive constant $C_q\in (1,\infty)$ such that
$$\varphi(x, st)\leq C_qs^{q}\varphi(x,t)\quad\text{for any}\,x\in\rn, t\in(0,\infty)\ \text{and}\ s\in[1,\infty).$$
\item[(ii)]The critical uniformly lower and upper type indices of $\varphi$ are defined by
$$i(\varphi)=\sup\left\{p\in[0, \infty):\ \varphi \text{~is~ of~ uniformly lower~ type~} p\right\}$$
and
$$I(\varphi)=\inf\left\{q\in[0, \infty):\ \varphi \text{~is~ of~ uniformly upper~ type~} q\right\},$$
respectively.
\end{enumerate}
\end{definition}

\begin{definition}
Let $\varphi:\rn\times[0,\infty)\to[0,\infty)$ be a function. Assume that
$\varphi(\cdot,t)$ is measurable for each
$t\geq0$. For $1\leq q<\infty$, we write
$\varphi\in\mathbb{A}_q(\rn)$ if for each $t>0$, $\varphi(\cdot,t)$ is locally integrable and nonnegative and there exists  $C>0$ such that, for every ball
$B\subset\rn$ and every $t>0$,
$$
\begin{cases}
\displaystyle
\left(\frac{1}{|B|}\int_B\varphi(x,t)\,dx\right)
\left(\frac{1}{|B|}\int_B\varphi(x,t)^{-1/(q-1)}\,dx\right)^{q-1}
\leq C, & 1<q<\infty;\\[8pt]
\displaystyle
\frac{1}{|B|}\int_B\varphi(x,t)\,dx
\leq C\,\operatorname*{ess\,inf}_{x\in B}\varphi(x,t), & q=1.
\end{cases}
$$
Moreover, we set $\mathbb{A}_\infty(\rn):=\bigcup_{1\leq q<\infty}\mathbb{A}_q(\rn)$.
\end{definition}

\begin{definition}
A Musielak-Orlicz function $\varphi$ is said to be a growth function if $\varphi\in\mathbb{A}_{\infty}(\rn)$,  $\varphi$ is of uniformly upper type $1$ and of uniformly lower type $p$ for some $p\in(0, 1]$.
\end{definition}

For a growth function $\varphi$, the critical uniformly lower and upper type indices of $\varphi$
(i.\,e. $i(\varphi)$ and $I(\varphi)$) satisfy
$0<i(\varphi)\leq I(\varphi)\leq 1$.

Let $\mathcal S(\rn)$ denote the Schwartz space and
$\mathcal S'(\rn)$ be its dual space, equipped with the
weak*-topology.

\begin{definition}\label{Musielak-Orlicz-3}
Let $\varphi$ be a growth function with critical
uniformly lower type index $i(\varphi)$.
\begin{enumerate}
\item[(i)]
The Musielak-Orlicz-Lebesgue space $L^\varphi(\rn)$
consists of all measurable functions $f$ satisfying
$\int_{\rn}\varphi(x,|f(x)|/\lambda)\,dx<\infty$ for some $\lambda>0$.
For $f\in L^\varphi(\rn)$, define
$$\|f\|_{L^\varphi(\rn)}=\inf\left\{\lambda>0:\,\int_{\rn}
\varphi\left(x,|f(x)|/\lambda\right)\,dx\leq 1\right\}.$$
\item[(ii)]
Let
$$\mathcal S_0(\rn)
=\left\{\phi\in\mathcal S(\rn):\,\sup_{|\alpha|\leq 1}\sup_{z\in\rn}
(1+|z|)^{2(n+1)}|\partial^\alpha\phi(z)|\leq 1\right\}.$$
For $\phi\in\mathcal S(\rn)$ and $t>0$, write
$\phi_t(z):=t^{-n}\phi(z/t)$.
For any $x\in\rn$, define
\begin{align}\label{eqM-1.7}
\mathfrak{M}f(x)
=\sup_{\phi\in\mathcal S_0(\rn)}\sup_{\substack{t>0 , \\ |y-x| < t}}|(f*\phi_t)(y)|
\end{align}
as the nontangential grand maximal function of
$f\in\mathcal S'(\rn)$.
\item[(iii)]
Assume that $m(\varphi):=\lfloor n(q(\varphi)/i(\varphi)-1)\rfloor=0$,
where $q(\varphi):=\inf\{q\geq 1:\varphi\in\mathbb{A}_q(\rn)\}$.
We define the Musielak-Orlicz-Hardy space $H^{\varphi}(\rn)$ as the space of all distributions $f$ such that $\mathfrak{M}f\in L^{\varphi}(\rn)$. The (quasi-) norm on this space is given by
$$\|f\|_{H^\varphi(\rn)}=\|\mathfrak{M} f\|_{L^\varphi(\rn)}.$$
In particular, for $\varphi(t)=t$,
the space $H^\varphi(\rn)$ reduces to the classical
Hardy space $H^{1}(\rn)$.
\end{enumerate}
\end{definition}

Liang and Yang \cite{L-Y-2013} introduced and investigated the following Orlicz-BMO space, which serves as a generalization of the classical $\mathrm{BMO}$ space.

\begin{definition}
Let $\varphi :[0,\infty)\rightarrow [0,\infty)$ be a growth function.
The Orlicz-BMO space $\mathrm{BMO}_{\varphi}(\rn)$ is defined as the set of all locally integrable functions $g$ on $\rn$ satisfying
\begin{align*}
\|g\|_{\mathrm{BMO}_{\varphi}(\rn)}=\sup_{B\subset\mathbb{R}^{n}}
\frac{1}{\|{\mathbf 1}_{B}\|_{L^{\varphi}(\rn)}}
\int_{B}|g(x)-g_B|\,dx<\infty,
\end{align*}
where the supremum is taken over all balls $B\subset\mathbb{R}^{n}$. Define
$$\|g\|_{\mathrm{BMO}^{+}_{\varphi}(\rn)}
=\|g\|_{\mathrm{BMO}_{\varphi}(\rn)}+\fint_{B(0,\, 1)} |g(x)|\,dx.$$
In particular, the $\mathrm{BMO}_{\varphi}(\rn)$ reduces to $\mathrm{BMO}(\rn)$ whenever $\varphi(t)=t$. In boundedness statements for $T$ and $\Pi_2$ below, we equip
$\mathrm{BMO}_\varphi(\rn)$ with the norm
$\|\cdot\|_{\mathrm{BMO}_\varphi^+(\rn)}$.
For more research on $\mathrm{BMO}$ type spaces, see \cite{F2026, F-L-JFA-2023, FLZ25, F-L2023}.
\end{definition}

\begin{definition}\label{def-1}
Let $\varphi: [0,\infty)\rightarrow [0,\infty)$ be a growth function. For any $s>0$, define
\begin{align}\label{eq-psi-1}
\psi(s)=\frac{\|\mathbf{1}_{B(0,s)}\|_{L^\varphi(\mathbb{R}^n)}}{s^n}.
\end{align}
\end{definition}

Associated to $\varphi$, define $\psi$ as in \eqref{eq-psi-1}.
For any $x\in\rn$ and $t\in (0,\infty)$, denote
\begin{align*}
\Phi_\ast(t)=\inf\left\{\rho\in(0,\infty):\, \
 \frac{\int^{2}_{\min\{1, \,{\rho}^{-1/n}\}}\frac{\psi(s)}{s}\,ds}
{\|{\mathbf 1}_{B(0,\, {\rho}^{-1/n})}\|_{L^{\varphi}(\rn)}}\geq t\right\}
\end{align*}
and
\begin{align*}
\Phi^\ast(x, t)=\inf\left\{\rho\in(0,\infty):\, \
 \frac{\int^{e+|x|}_{1}\frac{\psi(s)}{s}\,ds}
{\|{\mathbf 1}_{B(0,\, {\rho}^{-1/n})}\|_{L^{\varphi}(\rn)}}\geq t\right\}.
\end{align*}
Furthermore, let
\begin{align}\label{eq1.10}
\Phi(x, t)=
\min\left\{t,\, \Phi_\ast(t),\, \Phi^\ast(x,t)\right\}.
\end{align}
Set $\Phi(x, 0)=0$.

\begin{theorem}\label{theorem-Phi-1}
Let $\varphi: [0,\infty)\rightarrow [0,\infty)$ be a growth function satisfying
\begin{align}\label{eq1.11-JGA}
n/(n+1)<i(\varphi)\leq I(\varphi)=1.
\end{align}
Associated to $\varphi$, define $\Phi$ as in \eqref{eq1.10}. Then there exist two bounded bilinear operators
\begin{align*}
S: \ H^{\varphi}(\mathbb{R}^{n})\times\mathrm{BMO}_{\varphi}(\rn)\to L^{1}(\mathbb{R}^{n})
\end{align*}
and
\begin{align*}
T: \ H^{\varphi}(\mathbb{R}^{n})\times\mathrm{BMO}_{\varphi}(\rn)\to H^{\Phi}(\mathbb{R}^{n})
\end{align*}
such that for any $(f,\,g)\in H^{\varphi}(\mathbb{R}^{n})\times\mathrm{BMO}_{\varphi}(\rn)$,
\begin{align*}
f\times g=S(f,\,g)+T(f,g)\quad \text{in}\ \ \mathcal{S}'(\rn).
\end{align*}
Moreover, for any $(f,\,g)\in H^{\varphi}(\mathbb{R}^{n})\times\mathrm{BMO}_{\varphi}(\rn)$,
there exists a positive constant $C$ independent of $f$ and $g$ such that
\begin{align*}
\|S(f,\,g)\|_{L^{1}(\mathbb{R}^{n})}\leq C\|f\|_{H^{\varphi}(\mathbb{R}^{n})}\|g\|_{\mathrm{BMO}_{\varphi}(\rn)}
\end{align*}
and
\begin{align*}
\|T(f,\,g)\|_{H^{\Phi}(\mathbb{R}^{n})}\leq C\|f\|_{H^{\varphi}(\mathbb{R}^{n})}\|g\|_{\mathrm{BMO}^{+}_{\varphi}(\rn)}.
\end{align*}
\end{theorem}

\begin{remark}
\begin{enumerate}
\item[\rm (i)]The decomposition in Theorem~\ref{theorem-Phi-1} is optimal in the following dual sense: if $\mathcal Y$ embeds continuously into $H^\Phi(\rn)$ and
the same bounded bilinear decomposition holds with $\mathcal Y$ in place of $H^\Phi(\rn)$, then
\begin{align}\label{duiouxing-1}
L^\infty(\rn)\cap\mathcal Y^*=L^\infty(\rn)\cap[H^\Phi(\rn)]^*.
\end{align}
In fact, for $X=\mathcal Y$ or $H^\Phi(\rn)$, we interpret $L^\infty(\rn)\cap X^*$ as
the bounded functions whose integral pairing on $X\cap L^1(\rn)$
extends continuously to $X$.
The inclusion from right to left in \eqref{duiouxing-1} follows from the continuous
embedding of $\mathcal Y$ into $H^\Phi(\rn)$.
Conversely, for $h\in L^\infty(\rn)\cap {\mathcal Y}^*$ and any
$(\varphi,\infty,0)$-atom $a$, we have
$T_{\mathcal Y}(a,g)=ag-S_{\mathcal Y}(a,g)\in \mathcal Y\cap L^1(\rn)$, so that
$$\left|\int_{\rn} a(x)g(x)h(x)\,dx\right|\ls_h \|g\|_{\mathrm{BMO}_\varphi^+(\rn)},$$
which, together with the estimate of the average of $|gh|$ on
$B(0,1)$, shows that $h$ is a pointwise multiplier on
$\mathrm{BMO}_\varphi(\rn)$.
By \cite[Theorem~1.8]{F-L2024} and the Hardy--Campanato duality with
the integral pairing\footnote{By \eqref{eq1.10}, $\Phi(x,c|x|^{-n})\gtrsim_c |x|^{-n}/\log(e+|x|)$ for large $|x|$, so $u\in H^\Phi(\rn)\cap L^1(\rn)$ has mean zero, since otherwise $\mathfrak M u(x)\gtrsim |x|^{-n}$. For a fixed $\eta\in C_c^\infty(\rn)$ with $\int_\rn\eta=1$, the functions $u_\varepsilon=u*(\eta_\varepsilon-\eta_{1/\varepsilon})\in H^1(\rn)$ converge to $u$ in $L^1(\rn)$ and satisfy $\mathfrak M u_\varepsilon\ls\mathfrak M u$, so the integral pairing follows by passing to the limit.}, we obtain the reverse inclusion in \eqref{duiouxing-1}.

\item[\rm (ii)] If $\varphi(t)=t$, then $\varphi$ satisfies \eqref{eq1.11-JGA} since $I(\varphi)=i(\varphi)=1$. In this case, by Definition \ref{def-1}, we calculate and obtain that:
    $$\Phi(x, t)\approx \frac{t}{\log(e+|x|)+\log(e+t)}.$$
  Accordingly,
  $$H^{\Phi}(\rn)= H^{\log}(\rn).$$
  In this case, Theorem \ref{theorem-Phi-1} recovers the bilinear decomposition of $H^1(\rn)\times \mathrm{BMO}(\rn)$ in \cite{BGK12}, that is \eqref{BJK-2012-A}.
  \item[\rm (iii)]
  In the general case $I(\varphi)=1$, we recall  the condition of \cite[(1.11)]{F-L2024}
  as follows:
  \begin{align*}
\begin{cases}
1>1/i(\varphi)-1 \quad  & \mbox{when}\ n=1;\\
1>(\lfloor n(1/i(\varphi)-1)\rfloor+n-1)/n\quad  & \mbox{when}\ n\geq 2.
\end{cases}
\end{align*}
This condition is equivalent to \eqref{eq1.11-JGA}. So,
Theorem \ref{theorem-Phi-1} solves the open problem left in \cite[Remark~1.11 (iii)]{F-L2024}. The result is generalized to a class of growth functions satisfying condition $I(\varphi)=1$ without the assumption \eqref{eq1.12} being required.
In particular, Theorem \ref{theorem-Phi-1} covers these two typical examples:
$$\varphi(t)=t$$
and
$$\varphi(t)=\frac{t}{[\log(e+t)]^\beta} \quad \text{for any} \ t\in(0,\infty) \ \text{and} \ \beta\in(0,1].$$
\item[\rm (iv)] A problem closely related to the bilinear decomposition,
 recalling \cite[Section~5]{F-L2024}, we observe that the proofs of the boundedness estimates for Calder\'{o}n-Zygmund commutators on Orlicz-Hardy spaces are identical in the two cases $0<I(\varphi)<1$ and $I(\varphi)=1$.
 Thus,  \cite[Theorem~5.3]{F-L2024} holds under the case $I(\varphi)=1$.
\end{enumerate}
\end{remark}

As an application of Theorem \ref{theorem-Phi-1},
we supplement the div-curl estimate in \cite[Theorem~4.1]{F-L2024}
to the case $I(\varphi)=1$.

\begin{theorem}\label{curl-div-1}
Let $\varphi$ be as in Theorem \ref{theorem-Phi-1} and $\Phi$ be as in \eqref{eq1.10}.
If $\mathbf{F}\in H^{\varphi}(\mathbb{R}^{n};\, \mathbb{R}^{n})\cap L^{2}(\mathbb{R}^{n};\, \mathbb{R}^{n})$
and $\mathbf{G}\in\mathrm{BMO}_{\varphi}(\mathbb{R}^{n};\, \mathbb{R}^{n})$
satisfy
$\mathrm{curl}\, \mathbf{F}\equiv0$ in $(\cs'(\rn))^{n\times n}$
and $\mathrm{div}\, \mathbf{G}\equiv0$ in $\cs'(\rn),$
then
$\mathbf{F}\cdot\mathbf{G}\in H^{\Phi}(\mathbb{R}^{n})$ and there exists a positive constant $C$, independent of $\mathbf{F}$ and $\mathbf{G}$, such that
\begin{align*}
\|\mathbf{F}\cdot\mathbf{G}\|_{H^{\Phi}(\mathbb{R}^{n})}
\leq C\|\mathbf{F}\|_{H^{\varphi}(\mathbb{R}^{n};\, \mathbb{R}^{n})}\|\mathbf{G}\|_{\mathrm{BMO}^{+}_{\varphi}(\mathbb{R}^{n};\, \mathbb{R}^{n})}.
\end{align*}
\end{theorem}

\begin{remark}
In the proof of \cite[Theorem~4.1]{F-L2024}, the authors use the kernel
\begin{align*}
\theta_{\delta}(I, I')
=2^{-|j-j'|(\delta+n/2)}\left(\frac{2^{-j}+2^{-j'}}{2^{-j}+2^{-j'}+|x_{I}-x_{I'}|}\right)^{n+\delta}
\quad \text{with} \ \delta\in(0, 1/2].
\end{align*}
However, the decay of $\theta_\delta(I,I')$ is insufficient to
verify the almost-diagonal criterion in \cite[Definition~5.1 and Theorem~5.2]{YangYuanZhuo} over the full range of $i(\varphi)$ considered here. To obtain the div--curl estimate, we introduce the kernel $$\theta_{\sigma}(I, I')=2^{-|k-k'|(n/2+2-\sigma)}
\lf(\frac{\max\{2^{-k},\,2^{-k'}\}}{\max\{2^{-k},\,2^{-k'}\}+|x_I-x_{I'}|}\r)^{n+4-\sigma},$$
where $\sigma=\frac14\lf(1-n(1/i(\varphi)-1)\r)\in(0,1/4]$. With this choice of $\sigma$, we use \cite[Definition~5.1 and Theorem~5.2]{YangYuanZhuo} to obtain the following key boundedness:
$$\left\|\left\{\sum_{I\in\mathcal D}\sum_{\lambda\in E}
\left|\langle f,\psi_I^\lambda\rangle\right|
\theta_\sigma(I,I')
\right\}_{I'\in\mathcal D,\lambda'\in E}
\right\|_{\dot f_{\varphi,2}^{\,0}(\mathbb R^n)}
\ls\left\|\left\{
\langle f,\psi_I^\lambda\rangle\right\}_{I\in\mathcal D,\lambda\in E}
\right\|_{\dot f_{\varphi,2}^{\,0}(\mathbb R^n)}.$$
\end{remark}

The remainder of this article is organized as follows. In Section~\ref{s2}, we use a generalized inverse of $\varphi$
to derive a pointwise estimate for $\Phi$. Combined with a dyadic level-set
decomposition, this estimate yields the endpoint H\"older-type inequality
in Section~\ref{s3}, which controls $\|fg\|_{L^\Phi(\rn)}$ for
$f\in L^\varphi(\rn)$ and $g\in\mathrm{BMO}_\varphi(\rn)$.
To prove Theorem~\ref{theorem-Phi-1} in Section~\ref{s4}, we use wavelets
to decompose the distributional product into four bilinear terms and
estimate each term separately. The endpoint div--curl estimate in
$H^\Phi(\rn)$ is then obtained in Section~\ref{s5} by combining this
decomposition with bounds for the wavelet matrix coefficients of the
Riesz transforms.

Finally, we fix the notation and introduce the basic notions used throughout this article. Let $\mathbb{N}=\{1,2,\cdots\}$, $\mathbb{N}_0=\mathbb{N}\cup\{0\}$ and $\mathbb{Z}^n$ denote the set of all integer-coordinate vectors.
For $t\in[0,\infty)$, let $\lfloor t\rfloor$ denote the greatest integer
less than or equal to $t$ and $\lceil t\rceil$ denote the least integer
greater than or equal to $t$. For a multi-index
$\alpha=(\alpha_1,\ldots,\alpha_n)\in\mathbb{N}_0^n$, we write
$|\alpha|=\alpha_1+\cdots+\alpha_n$ and
$D^\alpha f=\partial_{x_1}^{\alpha_1}\cdots\partial_{x_n}^{\alpha_n}f$.
For a twice differentiable function $f$, we denote its Hessian matrix by
$D^2f=(\partial_{x_i}\partial_{x_j}f)_{1\le i,j\le n}$.
For any measurable set $E\subset\rn$, we write
\begin{align*}
\mathbf{1}_{E}(x)=
\begin{cases}
1, &x\in E;\\
0, &x\notin E.
\end{cases}
\end{align*}
For any Lebesgue measurable set $E\subset\rn$ with $0<|E|<\infty$ such that $g\in L^1(E)$, we write $$g_E=\fint_{E}g(x)\,dx=\frac{1}{|E|}\int_{E}g(x)\,dx.$$
Let $B=B(c_B,\rho)$ denote the open ball centered at $c_B$ with radius $\rho$.
Let $\omega_{n-1}$ and $\nu_n$ denote the surface area and the volume of the unit ball $B(0,1)$ in $\rn$, respectively.
For any $\rho>0$, denote
\begin{align*}
\begin{cases}
\rho_{min}=\min\{1,\, {\rho}^{-1/n}\};\\
\varphi^{\dagger}(\rho)=\sup\{s>0:\varphi(s)\leq \rho\};\\
b(\rho)=\varphi^{\dagger}(\rho)\widetilde{\psi}(\rho_{min}).
\end{cases}
\end{align*}
We write $m\ls n$ (resp.\, $m\gtrsim n$) if there exists a positive constant $C$ such that $m\leq Cn$ (resp.\, $m\geq Cn$) and denote $m\approx n$ if both $m\lesssim n$ and $n\lesssim m$ hold.

\section{Generalized Inverse and Estimates for \texorpdfstring{$\Phi$}{Phi}}\label{s2}

For the proofs in the subsequent sections, in this section, we introduce the generalized inverse function of growth function $\varphi$ in Definition \ref{def-2.2} and establish a key estimate of $\Phi$ in Lemma \ref{lemma-S-Y-1}, where $\Phi$ is as in \eqref{eq1.10}.

The subsequent lemma is introduced to confirm the well-definedness of the inverse function to be given.

\begin{lemma}\label{Generalized Inverse-set}
Let $\varphi: [0,\infty)\rightarrow [0,\infty)$ be a growth function. For each $u\in(0,\infty)$, define
$$\mathcal{A}_u=\{s>0: \varphi(s)\leq u\}.$$
Then $\mathcal{A}_u\neq\emptyset$ and $\sup\mathcal{A}_u \in (0,\infty)$.
\end{lemma}

\begin{proof}
By the definition of growth function, we assume that $\varphi(1)>0$, $\lim_{t\rightarrow\infty}\varphi(t)= \infty$ and $\varphi$ is of lower type $p\in(0,1]$. Then there exists a constant
$C_{p}\in (1,\infty)$ such that
$$\varphi(t)\leq C_{p}t^{p}\varphi(1) \quad \text{for all} \ t\in(0,1].$$
For any given $u>0$, pick
\begin{align*}
0<t_u=\min\lf\{1, \, \lf(\frac{u}{C_{p}\varphi(1)}\r)^{1/p}\r\}\leq 1,
\end{align*}
then
$$\varphi(t_u)\leq C_{p}t_u^{p}\varphi(1)\leq C_{p}\frac{u}{C_{p}\varphi(1)}\varphi(1)=u.$$
This implies $t_u\in \mathcal{A}_u$. So, $\mathcal{A}_u\neq\emptyset$.

For each $u\in(0,\infty)$, we use $\lim_{t\rightarrow\infty}\varphi(t)= \infty$ to obtain that there exists $R_u\in(0,\infty)$ such that
$$\varphi(R_u)>u.$$
Since $\varphi$ is non-decreasing, for any $s\geq R_u$, we have $\varphi(s)\geq\varphi(R_u)>u$. Hence
$$\{s>0: s\geq R_u\}\subset \{s>0: \varphi(s)>u\},$$
which further implies
$$\mathcal{A}_u= \{s>0: \varphi(s)\leq u\}\subset \{s>0: 0<s< R_u\}.$$
By this and $t_u\in \mathcal{A}_u$, we obtain that $0<\sup\mathcal{A}_u\leq R_u<\infty$, as desired.
\end{proof}

\begin{definition}\label{def-2.2}
Let $\varphi: [0,\infty)\rightarrow [0,\infty)$ be a growth function. For every $u>0$, the generalized inverse of $\varphi$ is defined by
$$\varphi^{\dagger}(u)=\sup\{s>0:\varphi(s)\leq u\}.$$\
Especially, if $u=\infty$, by the definition of $\varphi$, it follows that $\varphi^{\dagger}(u)=\infty$.
\end{definition}

We recall the following estimate from \cite[(2.3), p.~16]{F-L2024}.

\begin{lemma}\label{C+-C-}
Assume that $\varphi: [0,\infty)\rightarrow [0,\infty)$ is of lower type $p\in(0,1]$ and is of upper type $q\in(0,1]$. Then, for any $x\in\rn$ and $r\in(0,\infty)$,
\begin{align*}
\|{\mathbf 1}_{B(x,\, sr)}\|_{L^{\varphi}(\rn)}\leq
\begin{cases}
C_{p}s^{n/p}\|{\mathbf 1}_{B(x,\, r)}\|_{L^{\varphi}(\rn)}  &\text{as}\ s\in[1, \infty);\\
C_{q}s^{n/q}\|{\mathbf 1}_{B(x,\, r)}\|_{L^{\varphi}(\rn)}  &\text{as}\  s\in(0, 1],
\end{cases}
\end{align*}
where $C_{p}$ and $C_{q}$ are positive constants.
\end{lemma}

\begin{lemma}\label{lem:inverse-ball-norm}
Let $\rho>0$, $\varphi: [0,\infty)\rightarrow [0,\infty)$ be a growth function and $\psi$ be as in \eqref{eq-psi-1}.
\begin{enumerate}
\item[\rm (i)]Let $\nu_{n}=|B(0,1)|$. Then
\begin{align}\label{eq-2.10}
 \psi({\rho}^{-1/n})=\frac{\rho}{\varphi^{\dagger}(\rho/\nu_{n})}\approx \frac{\rho}{\varphi^{\dagger}(\rho)};
\end{align}
\item[\rm (ii)]For any $t\in (0,\infty)$, define
\begin{align}\label{eq-hat-1}
\widetilde{\psi}(t)=\sup_{0<s\leq t}\psi(s).
\end{align}
Denote $\rho_{min}=\min\{1,\, {\rho}^{-1/n}\}$ and $b(\rho)=\varphi^{\dagger}(\rho)\widetilde{\psi}(\rho_{min})$. Then
\begin{align*}
\begin{cases}
b(\rho)\approx \rho \quad  &\text{if}\ \rho\geq 1;\\
b(\rho)\ls \rho \quad  &\text{if}\ 0<\rho<1.
\end{cases}
\end{align*}
\end{enumerate}
\end{lemma}

\begin{proof}
To prove (i), for any $t>0$, we write $V_{t}:=\nu_n t^n=|B(0, t)|$.
Define
$$\mathcal{A}_{V_{t}^{-1}}:=\{s>0:\varphi(s)\leq V_{t}^{-1}\}.$$
By Lemma \ref{Generalized Inverse-set}, we see that $\mathcal{A}_{V_{t}^{-1}}$ is nonempty and
$$0<M_{t}:=\sup \mathcal{A}_{V_{t}^{-1}}<\infty.$$
From this and the definitions of $\varphi^\dagger$ and $V_{t}$,
it follows that
\begin{align}\label{eq-h(r)-1}
\|\mathbf{1}_{B(0, t)}\|_{L^\varphi(\mathbb{R}^n)}
&=\inf\left\{\lambda>0:\int_{\mathbb{R}^n}\varphi
\left(\frac{|\mathbf{1}_{B(0, t)}(x)|}{\lambda}\right)\,dx
\leq 1 \right\}\\
&=\inf\{\lambda>0:V_{t}\varphi(1/\lambda)\leq 1\}\notag\\
&=\inf\{1/s:s\in \mathcal{A}_{V_{t}^{-1}}\}\notag\\
&=\frac{1}{M_{t}}=\frac1{\varphi^\dagger(V_{t}^{-1})}
=\frac1{\varphi^\dagger\lf(\frac1{\nu_n t^n}\r)}\notag.
\end{align}
Taking $t={\rho}^{-1/n}$ with $\rho>0$, we use $\psi({\rho}^{-1/n})=\rho\|\mathbf{1}_{B(0, {\rho}^{-1/n})}\|_{L^\varphi(\mathbb{R}^n)}$ and obtain
$$\psi({\rho}^{-1/n})=\frac{\rho}{\varphi^\dagger(\rho/\nu_n)}.$$
Below, we only need to show $\varphi^\dagger(\rho)\approx\varphi^\dagger(\rho/\nu_n).$
In \eqref{eq-h(r)-1}, we take $t=\nu_n^{-1/n}\rho^{-1/n}$ and obtain
$\varphi^\dagger(\rho)=\frac{\nu_n\rho}{\psi(\nu_n^{-1/n}\rho^{-1/n})}
=\frac{1}{\|\mathbf{1}_{B(0, \nu_n^{-1/n}\rho^{-1/n})}\|_{L^\varphi(\mathbb{R}^n)}}$.
Further, by Lemma \ref{C+-C-}, we see that there exist constants $c>0$ and $C>0$ depending only on $n, \varphi$, such that
\begin{align*}
\lf\|\mathbf{1}_{B(0, \nu_n^{-1/n}\rho^{-1/n})}\r\|_{L^\varphi(\mathbb{R}^n)}
\leq c\lf\|\mathbf{1}_{B(0, \rho^{-1/n})}\r\|_{L^\varphi(\mathbb{R}^n)}
\leq C\lf\|\mathbf{1}_{B(0, \nu_n^{-1/n}\rho^{-1/n})}\r\|_{L^\varphi(\mathbb{R}^n)},
\end{align*}
which and $\varphi^\dagger(\rho)
=\frac{1}{\|\mathbf{1}_{B(0, \nu_n^{-1/n}\rho^{-1/n})}\|_{L^\varphi(\mathbb{R}^n)}}$ imply
$$\varphi^\dagger(\rho)=\frac{1}{\lf\|\mathbf{1}_{B(0, \nu_n^{-1/n}\rho^{-1/n})}\r\|_{L^\varphi(\mathbb{R}^n)}}\approx \frac{1}{\lf\|\mathbf{1}_{B(0, \rho^{-1/n})}\r\|_{L^\varphi(\mathbb{R}^n)}}
=\varphi^\dagger(\rho/\nu_n),$$
as desired.

\medskip
\item[\rm (ii)]
For any $\rho>0$, we use \cite[Lemma~2.6]{F-L2024} to derive
\begin{align}\label{eqprobar}
\widetilde{\psi}({\rho}^{-1/n})\approx \psi({\rho}^{-1/n}).
\end{align}
By this,  \eqref{eq-2.10} and the definition of $\psi$, we have
\begin{align}\label{eq.2.4}
\varphi^{\dagger}(\rho)\widetilde{\psi}({\rho}^{-1/n})
\approx \varphi^{\dagger}(\rho)\psi({\rho}^{-1/n}) \approx\|\mathbf{1}_{B(0,{\rho}^{-1/n})}\|^{-1}_{L^\varphi(\mathbb{R}^n)}
\|\mathbf{1}_{B(0,{\rho}^{-1/n})}\|_{L^\varphi(\mathbb{R}^n)}\rho
\approx \rho.
\end{align}
For the first case $\rho\geq 1$, according to the definition of $\rho_{min}$ and \eqref{eq.2.4},  it follows that
\begin{align*}
b(\rho)
=\varphi^{\dagger}(\rho)\widetilde{\psi}(\rho_{min})
=\varphi^{\dagger}(\rho)\widetilde{\psi}({\rho}^{-1/n})
\approx \rho.
\end{align*}
For the second case $0<\rho<1$, by the non-decreasing property of $\widetilde{\psi}$ (see \cite[Lemma~2.6]{F-L2024}) and \eqref{eq.2.4}, we obtain
$$b(\rho)=\varphi^{\dagger}(\rho)\widetilde{\psi}(\rho_{min})
=\varphi^{\dagger}(\rho)\widetilde{\psi}(1)
\ls \varphi^{\dagger}(\rho)\widetilde{\psi}({\rho}^{-1/n})
\approx \rho.$$
So, (ii) holds. We complete the proof of Lemma \ref{lem:inverse-ball-norm}.
\end{proof}

We use the case $m(\varphi)=0$ of \cite[Definition~2.9]{F-L2024} for $\Psi$ and define $\Psi_e$ below.
\begin{definition}
Let $\psi$ and $\widetilde{\psi}$ be as in \eqref{eq-psi-1} and \eqref{eq-hat-1}, respectively.
For any $x\in\rn$ and $\rho>0$, define
\begin{align}\label{psi-upp-low-12}
\Psi(x, \rho)
=\int^{2}_{\min\{1, \,\rho\}}\psi(\tau)\,\frac{d\tau}{\tau}
+\int^{\max\{\rho,\, e+|x|\}}_{1}\psi(\tau)\,\frac{d\tau}{\tau}
\end{align}
and
\begin{align}\label{Psie}
\Psi_{e}(x, \rho)=\int_{\min\{1,\,{\rho}^{-1/n}\}}^{e+|x|}
\widetilde{\psi}(\tau)\,\frac{d\tau}{\tau}.
\end{align}
\end{definition}

\begin{lemma}\label{Cal-Lemmma-2}
Let $\varphi: [0,\infty)\rightarrow [0,\infty)$ be a growth function. Suppose that $\psi$, $\widetilde{\psi}$, $\Phi$ and $\Psi_{e}$ are as in \eqref{eq-psi-1}, \eqref{eq-hat-1}, \eqref{eq1.10} and \eqref{Psie}, respectively. For every $K\geq 1$, there exists a constant $\eta>0$, depending only on $K$, $n$, and $\varphi$, such that, for every $x\in\rn$,
$\rho>0$ and $t>0$ satisfying
\begin{align}\label{eq-2.14}
t\leq K\left(\rho+\varphi^\dagger(\rho)\Psi_e(x,\rho)\right),
\end{align}
we have $\Phi(x,\eta t)\leq\rho$.
\end{lemma}

\begin{proof}
From \cite[Lemma~2.6]{F-L2024}, it follows that $\psi\approx\widetilde{\psi}$.
Thus, for any $x\in\rn$ and $\rho>0$,
\begin{align*}
\Psi_{e}(x, \rho)
\approx \int_{\min\{1, \, {\rho}^{-1/n}\}}^{e+|x|}\psi(\tau)\,\frac{d\tau}{\tau}
\ls\int_{\min\{1, \, {\rho}^{-1/n}\}}^{2}\psi(\tau)\,\frac{d\tau}{\tau}
+\int_{1}^{e+|x|}\psi(\tau)\,\frac{d\tau}{\tau},
\end{align*}
which and \eqref{eq-2.10} imply that there exists a constant $c_1>0$ such that
\begin{align}\label{eq-2.11}
\varphi^{\dagger}(\rho)\Psi_{e}(x, \rho)\leq c_{1}\frac{1}{\|\mathbf{1}_{B(0,{\rho}^{-1/n})}\|_{L^\varphi(\mathbb{R}^n)}}\lf(\int_{\min\{1, \, {\rho}^{-1/n}\}}^{2}\psi(\tau)\,\frac{d\tau}{\tau}
+\int_{1}^{e+|x|}\psi(\tau)\,\frac{d\tau}{\tau}\r).
\end{align}
Further, let $t>0$ be as in \eqref{eq-2.14}. Then we take $c_0=\min\{1,\, 1/c_1\}$ and derive that
\begin{align*}
&\max\lf\{\rho,\, \frac{1}{\|\mathbf{1}_{B(0,{\rho}^{-1/n})}\|_{L^\varphi(\mathbb{R}^n)}}\lf(\int_{\min\{1, \, {\rho}^{-1/n}\}}^{2}\psi(\tau)\,\frac{d\tau}{\tau}
+\int_{1}^{e+|x|}\psi(\tau)\,\frac{d\tau}{\tau}\r)\r\}\\
&\geq \frac{1}{2}\lf(\rho+\frac{1}{\|\mathbf{1}_{B(0,{\rho}^{-1/n})}\|_{L^\varphi(\mathbb{R}^n)}}\lf(\int_{\min\{1, \, {\rho}^{-1/n}\}}^{2}\psi(\tau)\,\frac{d\tau}{\tau}
+\int_{1}^{e+|x|}\psi(\tau)\,\frac{d\tau}{\tau}\r)\r)\notag\\
&\geq \frac{1}{2}\lf(\rho+ \frac{1}{c_1}\varphi^{\dagger}(\rho)\Psi_{e}(x, \rho)\r)\notag\\
&\geq \frac{c_0}{2}\lf(\rho+\varphi^{\dagger}(\rho)\Psi_{e}(x, \rho)\r)\geq \frac{c_0}{2K}t,\notag
\end{align*}
where the last inequality follows from \eqref{eq-2.14}. Taking $\eta=c_0/(4K)$,  we obtain
\begin{align}\label{2ent}
\max\lf\{\rho,\, \frac{1}{\|\mathbf{1}_{B(0,{\rho}^{-1/n})}\|_{L^\varphi(\mathbb{R}^n)}}\lf(\int_{\min\{1, \, {\rho}^{-1/n}\}}^{2}\psi(\tau)\,\frac{d\tau}{\tau}
+\int_{1}^{e+|x|}\psi(\tau)\,\frac{d\tau}{\tau}\r)\r\}\geq 2\eta t.
\end{align}
If $\rho\geq \frac{1}{\|\mathbf{1}_{B(0,{\rho}^{-1/n})}\|_{L^\varphi(\mathbb{R}^n)}}\lf(\int_{\min\{1, \, {\rho}^{-1/n}\}}^{2}\psi(\tau)\,\frac{d\tau}{\tau}+\int_{1}^{e+|x|}\psi(\tau)\,\frac{d\tau}{\tau}\r)$,
then we use \eqref{2ent} to obtain $\rho\geq 2\eta t\geq \eta t$. From this and the definition of $\Phi$ in \eqref{eq1.10}, it follows that
$$\Phi(x,\eta t)\leq \eta t< \rho.$$
If $\rho< \frac{1}{\|\mathbf{1}_{B(0,{\rho}^{-1/n})}\|_{L^\varphi(\mathbb{R}^n)}}\lf(\int_{\min\{1, \, {\rho}^{-1/n}\}}^{2}\psi(\tau)\,\frac{d\tau}{\tau}+\int_{1}^{e+|x|}\psi(\tau)\,\frac{d\tau}{\tau}\r)$,
then at least one of the inequalities
\begin{align}\label{U_1}
\frac{1}{\|\mathbf{1}_{B(0,{\rho}^{-1/n})}\|_{L^\varphi(\mathbb{R}^n)}}\int_{\min\{1,\,{\rho}^{-1/n}\}}^{2}\psi(\tau)\,\frac{d\tau}{\tau}\geq \eta t
\end{align}
and
\begin{align}\label{V_x-2}
\frac{1}{\|\mathbf{1}_{B(0,{\rho}^{-1/n})}\|_{L^\varphi(\mathbb{R}^n)}}\int_{1}^{e+|x|}\psi(\tau)\,\frac{d\tau}{\tau}\geq \eta t
\end{align}
must hold. When \eqref{U_1} holds, it follows that $$\rho\in\lf\{r\in(0,\infty):\,\frac{1}{\|\mathbf{1}_{B(0,{r}^{-1/n})}\|_{L^\varphi(\mathbb{R}^n)}}\int_{\min\{1, {r}^{-1/n}\}}^{2}\frac{\psi(\tau)}{\tau}\,d\tau\geq \eta t\r\},$$
which implies $\Phi_*(\eta t)\leq \rho$,
and hence
$\Phi(x,\eta t)\leq\Phi_*(\eta t)\leq \rho$.
When \eqref{V_x-2} holds, we have $$\rho\in\lf\{r\in(0,\infty):\,\frac{1}{\|\mathbf{1}_{B(0,{r}^{-1/n})}\|_{L^\varphi(\mathbb{R}^n)}}
\int_{1}^{e+|x|}\frac{\psi(\tau)}{\tau}\,d\tau\geq \eta t\r\}.$$
So,
$\Phi(x,\eta t)\leq\Phi^\ast(x,\eta t)\leq \rho$. In summary, for every $K\geq 1$, we choose $\eta=c_0/(4K)=\min\{1,\,1/c_1\}/(4K)$ and obtain the desired conclusion.
\end{proof}

\begin{lemma}\label{lemma-S-Y-1}
Let $\varphi:[0,\infty)\rightarrow[0,\infty)$ be a growth function.
Assume that $\Phi$ and $b$ are as in \eqref{eq1.10} and
Lemma \ref{lem:inverse-ball-norm}(ii), respectively.
For every $\delta>0$, there exist positive constants $c_{1,\delta}$
and $c_{2,\delta}$, depending only on $\delta$, $n$, and $\varphi$,
such that, for every $\rho>0$, $x\in\rn$ and $v\geq 0$,
\begin{align}\label{eq-25-c1c2}
\begin{cases}
\Phi(x,c_{1, \, \delta}b(\rho)v)\leq \rho+\frac{e^{\delta v}-1}{\rho(e+|x|)^{n+1}}, \quad  &\text{when}\ 1\leq \rho<\infty;\\
\Phi(x,c_{2, \, \delta}b(\rho)v)\leq \rho+\frac{e^{\delta v}-1}{(e+|x|)^{n+1}}, &\text{when}\ 0<\rho<1.
\end{cases}
\end{align}
\end{lemma}
\begin{proof}
If $v=0$, by $\Phi(x,0)=0$, we deduce that Lemma \ref{lemma-S-Y-1} holds. So, we assume $v>0$ below. To simplify notation, denote
$$J(x)=\frac{e^{\delta v}-1}{\rho(e+|x|)^{n+1}}\geq0.$$
Let $\Psi_{e}$ be as in \eqref{Psie}.
For any $x\in\rn$, if we claim that there exist constants $K_1, K_2\geq 1$ such that
\begin{align}\label{eq-2.15}
\begin{cases}
b(\rho)v\leq K_1(J(x)+\varphi^{\dagger}(\rho)\Psi_{e}(x, \rho)),\quad  &\text{when}\
1\leq \rho<\infty;\\
b(\rho)v\leq K_2(\rho J(x)+\varphi^{\dagger}(\rho)\Psi_{e}(x, \rho)), &\text{when}\ 0<\rho<1,
\end{cases}
\end{align}
then
\begin{align*}
\begin{cases}
b(\rho)v\leq K_1(\rho+J(x)+\varphi^{\dagger}(\rho+J(x))\Psi_{e}(x, \rho)), \quad  &\text{when}\
1\leq \rho<\infty;\\
b(\rho)v\leq K_2(\rho+\rho J(x)+\varphi^{\dagger}(\rho+\rho J(x))\Psi_{e}(x, \rho)), &\text{when}\ 0<\rho<1.
\end{cases}
\end{align*}
By this, we use Lemma \ref{Cal-Lemmma-2} to obtain that \eqref{eq-25-c1c2} holds.

It remains to show \eqref{eq-2.15}. On the one hand, if $\rho\geq 1$, then $\rho_{min}=\min\{1,\,{\rho}^{-1/n}\}={\rho}^{-1/n}$. By the definition of $J(x)$, we have
\begin{align*}
e^{\delta v}
&=1+J(x)\rho(e+|x|)^{n+1}\\
&\leq {\rho}^2(e+|x|)^{n+1}+J(x)\rho(e+|x|)^{n+1}\\
&={\rho}^2(e+|x|)^{n+1}\lf(1+J(x)/\rho\r),
\end{align*}
which implies
\begin{align*}
\delta v
&\leq2\ln{\rho}+(n+1)\ln(e+|x|)+\ln\lf(1+J(x)/\rho\r)\\
&\leq (n+1)\lf(\ln{\rho}+\ln(e+|x|)\r)+\ln\lf(1+J(x)/\rho\r).
\end{align*}
Therefore,
\begin{align}\label{eq-2.16}
\delta b(\rho)v
&\leq (n+1)b(\rho)\lf(\ln{\rho}+\ln(e+|x|)\r)+b(\rho)\ln\lf(1+J(x)/\rho\r)\\
&=:{\rm I} +{\rm II}\notag.
\end{align}
To estimate ${\rm II}$,  by Lemma \ref{lem:inverse-ball-norm}(ii), we see that there exists a constant $C'>0$ such that
\begin{align*}
{\rm II}\leq  C'\rho\ln\lf(1+J(x)/\rho\r)\leq C'\rho\frac{J(x)}{\rho}=C'J(x).
\end{align*}
To consider ${\rm I}$, by the property of $\widetilde{\psi}$ (see \cite[Lemma~2.6]{F-L2024}), we have
\begin{align*}
{\rm I}
&\leq n(n+1)b(\rho)\lf(\ln(e+|x|)+\frac{1}{n}\ln \rho\r)\\
&=n(n+1)b(\rho)\int_{{\rho}^{-1/n}}^{e+|x|}\,\frac{du}{u}\\
&\leq\frac{n(n+1)b(\rho)}{\widetilde{\psi}({\rho}^{-1/n})}
\int_{{\rho}^{-1/n}}^{e+|x|}\widetilde{\psi}(u)\,\frac{du}{u}\\
&\leq n(n+1)\varphi^{\dagger}(\rho)
\int_{\min\{1,\,{\rho}^{-1/n}\}}^{e+|x|}\widetilde{\psi}(u)\,\frac{du}{u}\\
&=n(n+1)\varphi^{\dagger}(\rho)
\Psi_{e}(x, \rho),
\end{align*}
where the penultimate step used the definition of $b(\rho)$ and $\rho\geq 1$.
So, by \eqref{eq-2.16} and estimations of ${\rm I}$ and ${\rm II}$, we derive
\begin{align*}
\delta b(\rho)v
\leq {\rm I} +{\rm II}
\leq n(n+1)\varphi^{\dagger}(\rho)
\Psi_{e}(x, \rho)+C'J(x).
\end{align*}
Thus, we take $K_1=\max\{1, \, n(n+1)/\delta, \, C'/\delta\}$ and obtain
\begin{align}\label{eq-2.19}
 b(\rho)v\leq K_1(J(x)+\varphi^{\dagger}(\rho)\Psi_{e}(x, \rho)).
\end{align}

On the other hand, if $0<\rho<1$, then $\rho_{min}=\min\{1,\,{\rho}^{-1/n}\}=1$. Using again the definition of $J(x)$, we deduce
\begin{align*}
e^{\delta v}=1+\rho J(x)(e+|x|)^{n+1}\leq (e+|x|)^{n+1}+\frac{\rho J(x)(e+|x|)^{n+1}}{\rho}=(e+|x|)^{n+1}(1+J(x)),
\end{align*}
which implies
$$\delta v\leq (n+1)\ln\lf(e+|x|\r)+\ln(1+J(x)).$$
Similar to the estimations of ${\rm I}$ and ${\rm II}$, by $\rho_{min}=\min\{1,\,{\rho}^{-1/n}\}=1$, the definition of $b(\rho)$ and Lemma \ref{lem:inverse-ball-norm}(ii), we see that
\begin{align*}
\delta b(\rho)v&\leq (n+1)b(\rho)\ln(e+|x|)+b(\rho)\ln(1+J(x))\\
&\leq (n+1)\varphi^{\dagger}(\rho)\widetilde{\psi}(1)\ln(e+|x|)+C'\rho J(x).
\end{align*}
Further, we use the monotonicity of $\widetilde{\psi}$ and $\rho_{min}=\min\{1,\,{\rho}^{-1/n}\}=1$ to obtain
\begin{align*}
\widetilde{\psi}(1)\ln(e+|x|)
=\widetilde{\psi}(1)\int_{1}^{e+|x|}\,\frac{du}{u}
\leq \int_{1}^{e+|x|}\,\widetilde{\psi}(u)\,\frac{du}{u}=\Psi_{e}(x, \rho).
\end{align*}
Combining the above two inequalities, we derive that
\begin{align*}
\delta b(\rho)v
\leq (n+1)\varphi^{\dagger}(\rho)\Psi_{e}(x, \rho)+C'\rho J(x).
\end{align*}
Thus, we take
$K_2=\max\{1,\, (n+1)/\delta, \, C'/\delta\}$ and obtain
\begin{align}\label{eq-2.20}
b(\rho)v\leq K_2(\rho J(x)+\varphi^{\dagger}(\rho)\Psi_{e}(x, \rho)).
\end{align}

Finally, combining the estimates for the two cases $\rho\geq 1$ and $0<\rho<1$ in \eqref{eq-2.19} and \eqref{eq-2.20}, respectively, we conclude that
\eqref{eq-2.15} holds. This ends the proof of Lemma \ref{lemma-S-Y-1}.
\end{proof}

\section{Dyadic decomposition and endpoint H\"older-type inequality}\label{s3}

In this section, the dyadic decomposition property of $\varphi(|f|)$ is discovered in Lemma \ref{lem-3.1}. By this, we establish an endpoint H\"older-type inequality (see Proposition \ref{Pro-3.7})
for products of functions in $L^\varphi(\mathbb{R}^n)$ and
$\mathrm{BMO}_\varphi(\mathbb{R}^n)$ by using a dyadic level-set
decomposition.

\begin{lemma}\label{f-finite}
Let $\varphi: [0,\infty)\rightarrow [0,\infty)$ be a growth function and $f\in L^\varphi(\rn)$.
Then $f$ is finite almost everywhere.
\end{lemma}
\begin{proof}
From the condition $f\in L^\varphi(\rn)$ and the definition of $L^\varphi$ norm,
it follows that
$$\int_{\rn}\varphi(|f(x)|/\lambda)\,dx<\infty\,\ \text{for some}\,\ \lambda>0.$$
If we claim $|\{x\in\rn:\,|f(x)|=\infty\}|>0$, then
\begin{align*}
\int_{\rn}\varphi(|f(x)|/\lambda)\,dx&=\int_{\{x\in\rn:\,|f(x)|=\infty\}}\varphi(|f(x)|/\lambda)\,dx
+\int_{\{x\in\rn:\,|f(x)|<\infty\}}\varphi(|f(x)|/\lambda)\,dx
=\infty.
\end{align*}
This contradicts $\int_{\rn}\varphi(|f(x)|/\lambda)\,dx<\infty$. Therefore, $$|\{x\in\rn:\,|f(x)|=\infty\}|=0,$$
which implies that $f$ is finite almost everywhere.
\end{proof}

\begin{remark}\label{f-finite-1}
Redefining $f$ on a null set if necessary, we assume that $f$ is finite everywhere below, that is, if we define $E=\{x\in\rn:\,|f(x)|=\infty\}$ and
\begin{align*}
\tilde{f}=
\begin{cases}
f,& x\in\rn\setminus E;\\
0,& x\in E,
\end{cases}
\end{align*}
then
$$\|\tilde{f}\|_{L^\varphi(\rn)}=\|f\|_{L^\varphi(\rn)}.$$
\end{remark}

\begin{lemma}\label{lem-3.1}
Let $\varphi: [0,\infty)\rightarrow [0,\infty)$ be a growth function.
Suppose that $f$ satisfies $\int_{\mathbb R^n}\varphi(|f(x)|)\,dx\leq1$. For every $k\in\mathbb Z$, denote
$$\rho_{k}=2^{k+1},\quad s_k=\varphi^{\dagger}(\rho_{k}),\quad \rho_{k,\,\min}=\min\{1,\,\rho_{k}^{-1/n}\}$$
and
$$E_k=\{x\in\mathbb R^n:2^k<\varphi(|f(x)|)\le2^{k+1}\}.$$
Then the sets $E_k$ are pairwise disjoint with
$$\sum_{k\in\mathbb Z}\rho_{k}|E_k|\leq 2$$
and
$$\{x\in\rn:\,f(x)\neq 0\}\subseteq\bigcup_{k}E_k.$$
Moreover, if $x\in E_k$,  then
\begin{align*}
|f(x)|\leq s_k.
\end{align*}
\end{lemma}
\begin{proof}
Based on the condition $\int_{\mathbb R^n}\varphi(|f(x)|)\,dx\leq1$, by the proof process of Lemma \ref{f-finite}, we find that $f$ is finite almost everywhere.
From this and $\varphi(t)>0$ for all $t\in(0,\infty)$, it follows that $0<\varphi(|f(x)|)<\infty$ for all $x\in\{y\in\rn:\,f(y)\neq 0\}$.
Therefore, every point $x\in\{y\in\rn:\,f(y)\neq 0\}$ belongs to a unique $E_k$,
which proves disjointness properties of the stratification and
$$\{x\in\rn:\,f(x)\neq 0\}\subseteq\bigcup_{k}E_k.$$
Further, we find that $\rho_{k}=2^{k+1}<2\varphi(|f(x)|)$ for all $x\in E_k$.
This, along with the disjointness of the sets $E_k$ and the condition $\int_{\mathbb R^n}\varphi(|f(x)|)\,dx\leq1$,  yields
\begin{align*}
\sum_{k\in\mathbb Z}\rho_{k}|E_k|
=\sum_{k\in\mathbb Z}\int_{E_k}\rho_{k}\,dx\leq
2\sum_{k\in\mathbb Z}
\int_{E_k}\varphi(|f(x)|)\,dx
\leq
2\int_{\mathbb R^n}\varphi(|f(x)|)\,dx
\leq2.
\end{align*}

In addition, if $x\in E_k$, then $\varphi(|f(x)|)\leq \rho_{k}$, which implies
$$|f(x)|\leq\sup\{u>0:\varphi(u)\le \rho_{k}\}=s_k.$$
This completes the proof of Lemma \ref{lem-3.1}.
\end{proof}

The following lemma follows from \cite[Proposition~3.5]{F-L-JFA-2023} or \cite[Lemma~2.11]{F-L2024}.

\begin{lemma}\label{JGA2024-lemma2.11}
Let $\varphi: [0,\infty)\rightarrow [0,\infty)$ be a growth function  with $n/(n+1)<i(\varphi)\leq 1$ and $\Psi$ as in \eqref{psi-upp-low-12}. Then, there exists a constant $C>0$ such that for any $g\in\mathrm{BMO}_{\varphi}(\rn)$ and ball $B=B(c_B, \rho)\subset \rn$,
\begin{align*}
|g_B|\leq C\Psi(c_B, \rho)\|g\|_{\mathrm{BMO}_{\varphi}^{+}(\rn)}.
\end{align*}
\end{lemma}

\begin{corollary}\label{lem:local-averages}
Let $\varphi: [0,\infty)\rightarrow [0,\infty)$ be a growth function with $n/(n+1)<i(\varphi)\leq 1$.
If $g\in\mathrm{BMO}_{\varphi}(\rn)$,
then there exists a constant $C_{\varphi}>0$ such that  for any ball $B=B(c_B, \rho)$ with $0<\rho\leq 1$
and every $x\in B$, the following inequality holds:
\begin{align}\label{eq:local-average-integral}
|g_B|\leq
C_{\varphi} \|g\|_{\mathrm{BMO}_{\varphi}^{+}(\rn)}
\int_{\rho}^{e+|x|}
\widetilde{\psi}(\tau)\,\frac{d\tau}{\tau},
\end{align}
where $\widetilde{\psi}$ is as in \eqref{eq-hat-1}.
In particular, if $\|g\|_{\mathrm{BMO}^{+}_{\varphi}(\rn)}\leq 1$, then
\begin{align}\label{eq:local-average-calibration}
\Phi\lf(x,c_{n, \varphi}\varphi^{\dagger}(\rho)|g_B|\r)\leq \rho,
\end{align}
where $\rho>0$, $x\in B=B(c_B, \rho_{min})$ with $\rho_{min}=\min\{1,\,\rho^{-1/n}\}$  and
$c_{n, \varphi}>0$ is a constant depending only on $n$ and $\varphi$.
\end{corollary}

\begin{proof}
Fix a ball $B=B(c_B, \rho)$ with $0<\rho\leq 1$.
By Lemma \ref{JGA2024-lemma2.11} and $\psi(\tau)\leq \tilde{\psi}(\tau)$, we have
\begin{align}\label{g_B-5}
|g_B|
&\leq C\|g\|_{\mathrm{BMO}_{\varphi}^{+}(\rn)}\lf(\int^{2}_{\rho}\psi(\tau)\,\frac{d\tau}{\tau}
+\int^{e+|c_B|}_{1}\psi(\tau)\,\frac{d\tau}{\tau}\r)\\
&\leq 2C\|g\|_{\mathrm{BMO}_{\varphi}^{+}(\rn)}\int_{\rho}^{e+|c_B|}\psi(\tau)\,\frac{d\tau}{\tau}\notag\\
&\leq 2C\|g\|_{\mathrm{BMO}_{\varphi}^{+}(\rn)}\int_{\rho}^{e+|c_B|}\tilde{\psi}(\tau)\,\frac{d\tau}{\tau}\notag.
\end{align}
Since $x\in B=B(c_B,\rho)$, $|c_B|\leq |x|+\rho\leq |x|+1$, which implies
\begin{align}\label{cb-2e-x}
 e+|c_B|\leq e+|x|+1\leq 2(e+|x|).
\end{align}
Based on the condition $n/(n+1)<i(\varphi)\leq 1$,
we assume that $\varphi$ is lower type $p\in(n/(n+1),i(\varphi)]$.
By this and \cite[Lemma~2.6]{F-L2024}, we see that $\widetilde{\psi}$ has upper type $\beta=n(1/p-1)\in[0,1)$. Thus there exists a constant $C_\beta\in(1,\infty)$ such that
\begin{align*}
\widetilde{\psi}(2t)
\leq C_\beta2^{\beta}\widetilde{\psi}(t)
\quad \text{for all} \ t>0.
\end{align*}
By this, \eqref{g_B-5} and \eqref{cb-2e-x}, we see that
\begin{align}
|g_B|
&\leq
2C\|g\|_{\mathrm{BMO}_{\varphi}^{+}(\rn)}\int_{\rho}^{2(e+|x|)}\widetilde{\psi}(\tau)\,\frac{d\tau}{\tau}\notag\\
&= 2C\|g\|_{\mathrm{BMO}_{\varphi}^{+}(\rn)}\lf(\int_{\rho}^{e+|x|}\widetilde{\psi}(\tau)\,\frac{d\tau}{\tau}
+\int_{e+|x|}^{2(e+|x|)}\widetilde{\psi}(\tau)\,\frac{d\tau}{\tau}\r)\notag\\
&= 2C\|g\|_{\mathrm{BMO}_{\varphi}^{+}(\rn)}\lf(\int_{\rho}^{e+|x|}\widetilde{\psi}(\tau)\,\frac{d\tau}{\tau}
+\int_{\frac{e+|x|}{2}}^{e+|x|}\widetilde{\psi}(2t)\,\frac{dt}{t}\r)\notag\\
&\leq
2C\|g\|_{\mathrm{BMO}_{\varphi}^{+}(\rn)}\lf(\int_{\rho}^{e+|x|}\widetilde{\psi}(\tau)\,\frac{d\tau}{\tau}
+C_\beta2^{\beta}\int_{\frac{e+|x|}{2}}^{e+|x|}
\widetilde{\psi}(t)\,\frac{dt}{t}\r)\notag\\
&\leq
2C\lf(1+C_\beta2^{\beta}\r)\|g\|_{\mathrm{BMO}_{\varphi}^{+}(\rn)}
\int_{\rho}^{e+|x|}\widetilde{\psi}(\tau)\,\frac{d\tau}{\tau},\notag
\end{align}
where the last step follows from $\rho\leq 1<(e+|x|)/2$. This implies that \eqref{eq:local-average-integral} holds.

Next, we apply Lemma \ref{Cal-Lemmma-2} and \eqref{eq:local-average-integral} to show \eqref{eq:local-average-calibration}.
Assume that $\|g\|_{\mathrm{BMO}_{\varphi}^{+}(\rn)}\leq 1$.
If $g_B=0$, then \eqref{eq:local-average-calibration} follows directly from
$\Phi(x,0)=0$.  So, we assume $g_B\neq0$.
Let $\rho>0$ and $\rho_{min}=\min\{1,\,{\rho}^{-1/n}\}$.
For any $x\in B=B(c_B,\rho_{min})$, by \eqref{eq:local-average-integral}, we have
$$|g_B|\leq C_{\varphi}\int_{\rho_{min}}^{e+|x|}
\widetilde{\psi}(\tau)\,\frac{d\tau}{\tau}=:C_{\varphi}\Psi_{e}(x, \rho).$$
Denote
$K=\max\{1,C_{\varphi}\}$.
Then
$$\varphi^{\dagger}(\rho)|g_B|\leq
C_{\varphi} \varphi^{\dagger}(\rho)\Psi_{e}(x, \rho)\leq K\lf(\rho+\varphi^{\dagger}(\rho)\Psi_{e}(x, \rho)\r).$$
Further, by $g_B\neq0$, we apply Lemma \ref{Cal-Lemmma-2} and $t=\varphi^{\dagger}(\rho)|g_B|$ to obtain that there exists $c_{n, \varphi}$ such that
$$\Phi\bigl(x,c_{n, \varphi}\varphi^{\dagger}(\rho)|g_B|\bigr)\leq \rho,$$
which implies \eqref{eq:local-average-calibration}. This ends the proof of Corollary \ref{lem:local-averages}.
\end{proof}

We recall the following John-Nirenberg inequality for functions in Orlicz-BMO space $\mathrm{BMO}_{\varphi}(\rn)$, which comes from \cite{L-Y-2013}.
As consequences of Lemma \ref{J-N-1}, we have the following Corollary \ref{J-N-2} and Lemma \ref{lemma-3.5}.

\begin{lemma}\label{J-N-1}
Let $\varphi: [0,\infty)\rightarrow [0,\infty)$ be a growth function. If $g\in\mathrm{BMO}_{\varphi}(\rn)$ with $\|g\|_{\mathrm{BMO}_{\varphi}(\rn)}\neq0$, then there exist positive constants $C_1$ and $C_2$, independent of $g$, such that, for every ball $B$ and every $\alpha\in(0,\infty)$,
\begin{align*}
\left|\{x\in B:\,|g(x)-g_B|>\alpha\}\right|
\leq C_1|B|
e^{\frac{-C_2\alpha}{\|g\|_{\mathrm{BMO}_{\varphi}(\rn)}}
\cdot \frac{|B|}{\|\mathbf{1}_B\|_{L^{\varphi}(\rn)}}}.
\end{align*}
\end{lemma}

\begin{corollary}\label{J-N-2}
Let $\varphi: [0,\infty)\rightarrow [0,\infty)$ be a growth function and $\widetilde{\psi}(\rho)=\sup_{0<s\leq \rho}\psi(s)$ with $\rho>0$, where  $\psi$ is as in \eqref{eq-psi-1}.
There exists a constant $\delta_0>0$ such that, for every $g$ satisfying
$\|g\|_{\mathrm{BMO}_{\varphi}^{+}(\rn)}\leq 1$, and for every ball $B=B(c_B,\rho)$, it holds that
$$\fint_B
e^{\delta_0\frac{|g(x)-g_B|}{\widetilde\psi(\rho)}}\,dx
< 2.$$
\end{corollary}
\begin{proof}
If $\|g\|_{\mathrm{BMO}_{\varphi}(\rn)}=0$, then $|g(x)-g_B|=0$ for almost every $x\in B$. Therefore, Corollary \ref{J-N-2} holds clearly. So, we assume $\|g\|_{\mathrm{BMO}_{\varphi}(\rn)}\neq 0$ below.

Let $C_1$ and $C_2$ be as in Lemma \ref{J-N-1}. Assume that $C\in(0,\infty)$ is a constant satisfying $C>(C_1+1)/C_2$. Take
$$\delta_0=\nu_n/C.$$
Since $\|g\|_{\mathrm{BMO}_{\varphi}^{+}(\rn)}\leq 1$ and $\|g\|_{\mathrm{BMO}_{\varphi}(\rn)}\neq0$, we have $0<\|g\|_{\mathrm{BMO}_{\varphi}(\rn)}\leq 1$. By this, the Tonelli theorem and Lemma \ref{J-N-1}, we see that for any ball $B=B(c,\rho)\subset \rn$,
\begin{align*}
\fint_B e^{\delta_0\frac{|g(x)-g_B|}{\tilde\psi(\rho)}}\,dx
&\leq \fint_B e^{\delta_0\frac{|g(x)-g_B|}{\psi(\rho)}}\,dx\\
&\leq \fint_B e^{\frac{|g(x)-g_B|}{C\|g\|_{\mathrm{BMO}_{\varphi}(\rn)}}
\frac{\nu_n{\rho}^n}{\|\mathbf{1}_B\|_{L^{\varphi}(\rn)}}}\,dx\\
&=\frac{1}{|B|}\int_{B}\int_{0}^{\frac{|g(x)-g_B|}{C\|g\|_{\mathrm{BMO}_{\varphi}(\rn)}}
\frac{|B|}{\|\mathbf{1}_B\|_{L^{\varphi}(\rn)}}}e^t\,dt\,dx+1\\
&=\frac{1}{|B|}\int_{0}^{\infty}e^t
\int_{\left\{x\in B: |g(x)-g_B|>t
\frac{C\|g\|_{\mathrm{BMO}_{\varphi}(\rn)}
\|\mathbf{1}_B\|_{L^{\varphi}(\mathbb{R}^n)}}{|B|}\right\}} \,dx \,dt+1\\
&=\frac{1}{|B|}\int_{0}^{\infty}\left|\left\{x\in B: |g(x)-g_B|>t
\frac{C\|g\|_{\mathrm{BMO}_{\varphi}(\rn)}
\|\mathbf{1}_B\|_{L^{\varphi}(\mathbb{R}^n)}}{|B|}\right\}\right|e^t\,dt+1\\
&\leq C_1\int_{0}^{\infty} e^{-\lf(\frac{C_2t}{\|g\|_{\mathrm{BMO}_{\varphi}(\rn)}}
\frac{C\|g\|_{\mathrm{BMO}_{\varphi}(\rn)}\|\mathbf{1}_B\|_{L^{\varphi}
(\mathbb{R}^n)}}{|B|}\frac{|B|}{\|\mathbf{1}_B\|_{L^{\varphi}(\mathbb{R}^n)}}\r)}e^t\,dt+1\\
&= C_1\int_{0}^{\infty}e^{-(C_2C-1)t}\,dt+1\\
&< 2,
\end{align*}
where the last step used $C>(C_1+1)/C_2$. This ends the proof of Corollary \ref{J-N-2}.
\end{proof}

To simplify the subsequent discussion, for $0<\rho\leq 1$ and $j\in\mathbb{Z}^n$, define
\begin{align}\label{Qrpo-j}
Q_{\rho, \, j}=\frac{\rho}{\sqrt{n}}(j+[0,1)^n).
\end{align}
Its length is $\rho/\sqrt{n}$ and center is
\begin{align}\label{crho-j}
c_{\rho,j}=\frac{\rho}{\sqrt{n}}\lf(j+\frac{1}{2}(1,\dots,1)\r).
\end{align}
Denote $B_{\rho, \, j}=B(c_{\rho,j}, \, \rho)$. These half-open cubes are pairwise disjoint and cover the entire $\rn$. Since the semi-diagonal length of the cubes is $\rho/2$, it follows that $Q_{\rho, \, j}\subset B_{\rho, \, j}$.
In fact,
$$|Q_{\rho, \, j}|=\frac{\rho^n}{n^{n/2}}
\quad \text{and} \quad |B_{\rho, \, j}|=\nu_n \rho^n,$$
which implies
\begin{align*}
|B_{\rho, \, j}|=\nu_nn^{n/2}|Q_{\rho, \, j}|.
\end{align*}

\begin{lemma}\label{lemma-3.5}
Let $\varphi: [0,\infty)\rightarrow [0,\infty)$ be a growth function.
For $0<\rho\leq 1$ and $j\in \mathbb{Z}^n$, denote $$v_{\rho,j}(x)=\frac{|g(x)-g_{B_{\rho, \, j}}|}{\tilde\psi(\rho)}
\quad \text{for} \ x\in\rn.$$
If $g\in\mathrm{BMO}_{\varphi}(\rn)$ satisfies $\|g\|_{\mathrm{BMO}_{\varphi}^{+}(\rn)}\leq 1$, then there exists a positive constant $C_J$, independent of $\rho$ and $g$, such that
\begin{align}\label{eq-2.27}
\sum_{j\in \mathbb{Z}^n}\int_{Q_{\rho, \, j}}\frac{e^{\delta_0v_{\rho,j}(x)}-1}{(e+|x|)^{n+1}}\,dx< C_J,
\end{align}
where $\delta_0$ is as in Corollary \ref{J-N-2}.
\end{lemma}

\begin{proof}
If $\|g\|_{\mathrm{BMO}_{\varphi}^{+}(\rn)}=0$, then $g=0$ almost everywhere. So, $v_{\rho,j}(x)=0$ almost everywhere, so \eqref{eq-2.27} holds.
Below, we only consider the case $\|g\|_{\mathrm{BMO}_{\varphi}^{+}(\rn)}\neq0$.
Denote $a_0=1+1/e$ and $R_{\rho, \, j}=e+|c_{\rho,j}|$.
If $x\in B_{\rho, \, j}=B(c_{\rho,j}, \, \rho)$, then $|x-c_{\rho,j}|\leq \rho\leq 1$. Hence,
\begin{align*}
e+|x|\leq e+|c_{\rho,j}|+\rho\leq e+|c_{\rho,j}|+1\leq a_0R_{\rho, \, j}
\end{align*}
and
$$R_{\rho, \, j}=e+|c_{\rho,j}|\leq e+|x|+\rho\leq e+|x|+1\leq a_0(e+|x|).$$
Combining two inequalities above, we see that
\begin{align}\label{eq-31}
a_0^{-1}R_{\rho, \, j}\leq e+|x|\leq a_0R_{\rho, \, j}
\quad \text{for all} \ x\in B_{\rho, \, j}.
\end{align}
From $Q_{\rho, \, j}\subset B_{\rho, \, j}$ and \eqref{eq-31}, it follows that
\begin{align*}
\int_{Q_{\rho, \, j}}\frac{e^{\delta_0v_{\rho,j}(x)}-1}{(e+|x|)^{n+1}}\,dx
&\leq
a_0^{n+1}R_{\rho, \, j}^{-(n+1)}
\int_{B_{\rho, \, j}}(e^{\delta_0v_{\rho,j}(x)}-1)\,dx\\
&\leq
a_0^{n+1}R_{\rho, \, j}^{-(n+1)}
\int_{B_{\rho, \, j}}e^{\delta_0v_{\rho,j}(x)}\,dx\\
&< 2a_0^{n+1}R_{\rho, \, j}^{-(n+1)}|B_{\rho, \, j}|,
\end{align*}
where the last step is due to Corollary \ref{J-N-2}.
By $|B_{\rho, \, j}|=\nu_nn^{n/2}|Q_{\rho, \, j}|$ and \eqref{eq-31},
we have
$$R_{\rho, \, j}^{-(n+1)}|B_{\rho, \, j}|
\leq R_{\rho, \, j}^{-(n+1)}\nu_nn^{n/2}|Q_{\rho, \, j}|
\leq \nu_nn^{n/2}
a_0^{n+1}\int_{Q_{\rho, \, j}}(e+|x|)^{-(n+1)}\,dx.$$
Therefore, using the disjoint covering property of the cubes, it holds that
\begin{align*}
\sum_{j\in \mathbb{Z}^n}\int_{Q_{\rho, \, j}}
\frac{e^{\delta_0v_{\rho,j}(x)}-1}{(e+|x|)^{n+1}}\,dx
&\leq 2a_0^{n+1}\sum_{j\in \mathbb{Z}^n}R_{\rho, \, j}^{-(n+1)}|B_{\rho, \, j}|\\
&\leq 2a_0^{2(n+1)}\nu_nn^{n/2}
\sum_{j\in \mathbb{Z}^n}\int_{Q_{\rho, \, j}}(e+|x|)^{-(n+1)}\,dx\\
&=2a_0^{2(n+1)}\nu_nn^{n/2}
\int_{\mathbb R^n}\frac{1}{(e+|x|)^{n+1}}\,dx\\
&\leq 2a_0^{2(n+1)}\nu_nn^{n/2}\lf(
\int_{|x|\leq 1}\frac{1}{(e+|x|)^{n+1}}\,dx+\int_{|x|> 1}\frac{1}{(e+|x|)^{n+1}}\,dx\r)\\
&\leq 2a_0^{2(n+1)}\nu_nn^{n/2}\lf(
\int_{|x|\leq 1}\frac{1}{e^{n+1}}\,dx
+\int_{|x|> 1}\frac{1}{|x|^{n+1}}\,dx\r)\\
&\leq 2a_0^{2(n+1)}\nu_nn^{n/2}\lf(
\nu_ne^{-n-1}
+\int_{S^{n-1}}\int_{1}^{\infty}r^{-n-1}r^{n-1}dr\,dx'\r)\\
&= 2a_0^{2(n+1)}\nu_nn^{n/2}\lf(\nu_ne^{-n-1}+\omega_{n-1}\r).
\end{align*}
Therefore, we take $C_J=2a_0^{2(n+1)}\nu_nn^{n/2}\lf(\nu_ne^{-n-1}+\omega_{n-1}\r)$ and obtain Lemma \ref{lemma-3.5}.
\end{proof}

\begin{lemma}\label{prop-1}
Let $\varphi: [0,\infty)\rightarrow [0,\infty)$ be a growth function with $n/(n+1)<i(\varphi)\leq1$. Assume that $f$ and $g$ satisfy
$$\int_{\rn}\varphi(|f(x)|)\,dx\leq 1
\quad\text{and}\quad
\|g\|_{\mathrm{BMO}_{\varphi}^{+}(\rn)}\leq 1.$$
Then there exist positive constants $c_*, C_0$ independent of $f$ and $g$, such that
\begin{align*}
\int_{\rn}\Phi(x,c_*|fg|)\,dx< C_0.
\end{align*}
\end{lemma}
\begin{proof}
For every $k\in\mathbb Z$, denote $E_k=\{x\in\mathbb R^n:2^k<\varphi(|f(x)|)\le2^{k+1}\}$,
$${\rho}_k=2^{k+1},\quad s_k=\varphi^{\dagger}({\rho}_k) \quad \text{and} \quad \rho_{k, \,\min}=\min\{1,\,{\rho}_k^{-1/n}\}.$$
By Lemma \ref{lem-3.1}, for any $x\in E_k$, we have
$$|f(x)|\leq s_k \quad \text{and} \quad  \sum_{k\in\mathbb Z}{\rho}_k|E_k|\leq 2.$$
For the $k$-th level, we use the grid defined above.
Let $\widetilde\psi$, $Q_{\rho_{k, \,\min}, \, j}$ and $c_{\rho_{k, \,\min}, \, j}$ be as in
\eqref{eq-hat-1}, \eqref{Qrpo-j} and \eqref{crho-j}, respectively.
Denote $B_{k, \, j}=B_{\rho_{k, \,\min}, \, j}=B(c_{\rho_{k, \,\min}, \, j}, \rho_{k, \,\min})$
and
$$v_{k,j}(x)=\frac{|g(x)-g_{B_{k,j}}|}{\widetilde\psi(\rho_{k, \,\min})}.$$

By Corollary \ref{lem:local-averages}, there exists a constant $c_{\varphi}>0$ such that for any $x\in Q_{\rho_{k, \,\min}, \, j}$,
\begin{align*}
\Phi(x,c_{\varphi}s_k|g_{B_{k, \, j}}|)\leq \rho_{k}.
\end{align*}
Assume that $\delta_0$ is as in Corollary \ref{J-N-2}. By Lemma \ref{lemma-S-Y-1},
there exist constants $c_{1, \, \delta_0}, c_{2, \, \delta_0}>0$ such that  \eqref{eq-25-c1c2} holds.
Set
\begin{align*}
c_0=\min\{c_{1, \, \delta_0},\,c_{2, \, \delta_0}\} \quad \text{and} \quad c_*=\min\{c_{\varphi},\,c_0\}/2.
\end{align*}
If $x\in E_k\cap Q_{\rho_{k, \,\min}, \, j}$, by $|f(x)|\leq s_k$, we have
\begin{align*}
|f(x)g(x)|
\leq s_k|g(x)|\leq s_k|g_{B_{k, \, j}}|+s_k|g(x)-g_{B_{k, \, j}}|.
\end{align*}
According to \cite[Lemma~2.12]{F-L2024}, we find that $\Phi(x,t)$ is a growth function in $t$ and it is non-decreasing in $t$. So, we deduce
\begin{align}\label{eq-3.36}
\Phi(x,c_*|fg|)&\leq \Phi(x,c_*(s_k|g_{B_{k, \, j}}|+s_k|g(x)-g_{B_{k, \, j}}|))\\
&\leq \Phi(x,2c_*s_k|g_{B_{k, \, j}}|)+\Phi(x,2c_*s_k|g(x)-g_{B_{k, \, j}}|)\notag\\
&\leq \Phi(x,c_{\varphi}s_k|g_{B_{k, \, j}}|)+\Phi(x,2c_*s_k\widetilde{\psi}(\rho_{k, \,\min})v_{k,j})\notag\\
&= \Phi(x,c_{\varphi}s_k|g_{B_{k, \, j}}|)+\Phi(x,2c_*b({\rho}_k)v_{k,j})\notag\\
&\leq {\rho}_k+\Phi(x,c_0b({\rho}_k)v_{k,j}).\notag
\end{align}
Further, by $c_0=\min\{c_{1, \, \delta_0},\,c_{2, \, \delta_0}\}$, we use Lemma \ref{lemma-S-Y-1} to obtain
\begin{align}\label{eq-3.37}
\Phi(x,c_0b({\rho}_k)v_{k,j})
\leq
\begin{cases}
{\rho}_k+\frac{e^{\delta_0 v_{k,j}}-1}{{\rho}_k(e+|x|)^{n+1}},
& {\rho}_k\ge1;\\[1mm]
{\rho}_k+\frac{e^{\delta_0 v_{k,j}}-1}{(e+|x|)^{n+1}},
& {\rho}_k<1.
\end{cases}
\end{align}
Combining \eqref{eq-3.36} and \eqref{eq-3.37}, for $x\in E_k\cap Q_{\rho_{k, \,\min}, \, j}$, we conclude that
\begin{align}\label{eq-3.38}
\Phi(x,c_*|fg|)\leq
\begin{cases}
2{\rho}_k+\frac{e^{\delta_0 v_{k,j}}-1}{{\rho}_k(e+|x|)^{n+1}},
& {\rho}_k\ge1;\\[1mm]
2{\rho}_k+\frac{e^{\delta_0 v_{k,j}}-1}{(e+|x|)^{n+1}},
& {\rho}_k<1.
\end{cases}
\end{align}

Next, we denote
$\Omega_{1}=\{k\in\mathbb{Z}:\,{\rho}_k\geq 1\}=\{k\in\mathbb{Z}:\,k\geq-1\}$ and
$\Omega_{2}=\{k\in\mathbb{Z}:\,{\rho}_k< 1\}=\{k\in\mathbb{Z}:\,k<-1\}$.
Note that $\Phi(x,c_*|fg|)=\Phi(x,0)=0$ for $x\in\{y\in\rn:\,f(y)=0\}$.
By this and \eqref{eq-3.38}, we write
\begin{align*}
\int_{\rn}\Phi(x,c_*|fg|)\,dx
&=\int_{\{x\in\rn:\,f(x)=0\}}\Phi(x,c_*|fg|)\,dx+
\int_{\{x\in\rn:\,f(x)\neq 0\}}\Phi(x,c_*|fg|)\,dx\\
&=0+\sum_{k\in \mathbb{Z}}\sum_{j\in\mathbb{Z}^n}
\int_{E_k\cap Q_{\rho_{k, \,\min}, \, j}}\Phi(x,c_*|fg|)\,dx\\
&\leq \sum_{k\in \mathbb{Z}}\sum_{j\in\mathbb{Z}^n}
\int_{E_k\cap Q_{\rho_{k, \,\min}, \, j}}2{\rho}_k\,dx+\sum_{k\in\Omega_{1}}\sum_{j\in\mathbb{Z}^n}\int_{E_k\cap Q_{\rho_{k, \,\min}, \, j}}\frac{e^{\delta_0 v_{k,j}}-1}{{\rho}_k(e+|x|)^{n+1}}\,dx\\
&\qquad+\sum_{k\in\Omega_{2}}\sum_{j\in\mathbb{Z}^n}\int_{E_k\cap Q_{\rho_{k, \,\min}, \, j}}\frac{e^{\delta_0 v_{k,j}}-1}{(e+|x|)^{n+1}}\,dx\\
&=:{\rm I_{1}}+{\rm I_{2}}+{\rm I_{3}}.
\end{align*}

To estimate ${\rm I_{1}}$, for every fixed $k\in \mathbb{Z}$, we see that cubes $Q_{\rho_{k, \,\min}, \, j}$ are pairwise disjoint and cover the entire $\rn$. Then
$$\sum_{j\in\mathbb{Z}^n}|E_k\cap Q_{\rho_{k, \,\min}, \, j}|=|E_k|.$$
Therefore, by Lemma \ref{lem-3.1}, we derive
\begin{align*}
{\rm I_{1}}=\sum_{k\in \mathbb{Z}}\sum_{j\in\mathbb{Z}^n}
\int_{E_k\cap Q_{\rho_{k, \,\min}, \, j}}2{\rho}_k\,dx
=2\sum_{k\in \mathbb{Z}}{\rho}_k|E_k|&\leq 4.
\end{align*}

Now, we consider ${\rm I_{2}}$. Let $C_J$ be as in Lemma \ref{lemma-3.5}.
By Lemma \ref{lemma-3.5} and the definition of ${\rho}_k$, we have
\begin{align*}
\rm I_{2}&=
\sum_{k\in\Omega_{1}}{\rho}_k^{-1}
\sum_{j\in\mathbb{Z}^n}\int_{E_k\cap Q_{\rho_{k, \,\min}, \, j}}\frac{e^{\delta_0 v_{k,j}}-1}{(e+|x|)^{n+1}}\,dx\\
&\leq \sum_{k\in\Omega_{1}}{\rho}_k^{-1}
\sum_{j\in\mathbb{Z}^n}\int_{Q_{\rho_{k, \,\min}, \, j}}\frac{e^{\delta_0 v_{k,j}}-1}{(e+|x|)^{n+1}}\,dx\\
&<C_J \sum_{k\in\Omega_{1}}{\rho}_k^{-1}
=C_J\sum_{k=-1}^{\infty}2^{-(k+1)}=2C_J.
\end{align*}

Finally, we estimate ${\rm I_{3}}$.
For $k\in\Omega_{2}$ and $\rho_{k,\,\min}=\min\{1,{\rho}_k^{-1/n}\}=1$,
in this case, we denote
$Q_j=Q_{1,j}$, $B_j=B_{1,j}$ and
$$v_j(x)=\frac{|g(x)-g_{B_j}|}{\widetilde\psi(1)}.$$
Hence, for every $k\in\Omega_{2}$, we find that
$$Q_{\rho_{k, \,\min}, \, j}=Q_j,
\quad B_{k, \, j}=B_j
\quad \text{and} \quad v_{k,j}=v_j.$$
By this, Fubini's theorem and Lemma \ref{lemma-3.5}, we see that
\begin{align*}
{\rm I_{3}}
&=\sum_{k\in\Omega_{2}}
\sum_{j\in\mathbb{Z}^n}\int_{E_k\cap Q_{\rho_{k, \,\min}, \, j}}\frac{e^{\delta_0 v_{j}}-1}{(e+|x|)^{n+1}}\,dx\\
&= \sum_{j\in\mathbb{Z}^n}\int_{Q_j}
\left(\sum_{k\in\Omega_{2}}\mathbf{1}_{E_k}(x)\right)\frac{e^{\delta_0 v_{j}}-1}{(e+|x|)^{n+1}}\,dx\\
&\leq \sum_{j\in\mathbb{Z}^n}\int_{Q_j}\frac{e^{\delta_0 v_{j}}-1}{(e+|x|)^{n+1}}\,dx\\
&<C_J.
\end{align*}

Therefore, combining the estimations of ${\rm I_{1}}$, ${\rm I_{2}}$ and ${\rm I_{3}}$, we conclude that
\begin{align*}
\int_{\rn}\Phi(x,c_*|fg|)\,dx
\leq {\rm I_{1}}+{\rm I_{2}}+{\rm I_{3}}
< 4+2C_J+C_J.
\end{align*}
This ends the proof of Lemma \ref{prop-1}.
\end{proof}

\begin{proposition}\label{Pro-3.7}
Let $\varphi: [0,\infty)\rightarrow [0,\infty)$ be a growth function with $n/(n+1)<i(\varphi)\leq 1$. If $f\in L^{\varphi}(\rn)$ and $g\in \mathrm{BMO}_{\varphi}(\rn)$, then there exists a positive constant $C>0$ independent of $f$
and $g$ such that
$$\|fg\|_{L^{\Phi}(\rn)}\leq C\|f\|_{L^{\varphi}(\rn)}\|g\|_{\mathrm{BMO}_{\varphi}^{+}(\rn)}.$$
\end{proposition}
\begin{proof}
If $g=0$, then Proposition \ref{Pro-3.7} holds clearly. So, we only consider $g\neq 0$ below.

\medskip

{\it Step 1:  If $\int_{\rn}\varphi(|f(x)|)\,dx\leq 1$ and $\|g\|_{\mathrm{BMO}_{\varphi}^{+}(\rn)}\leq 1$, then there exist $\theta_0\in(0,1)$ and a constant $c_*$ such that
\begin{align}\label{eq-3.47}
\|fg\|_{L^{\Phi}(\rn)}\leq C_*:=1/(\theta_0c_*).
\end{align}}
To verify \eqref{eq-3.47}, by \cite[Lemma~2.12]{F-L2024}, we have $i(\Phi)\geq i(\varphi)>n/(n+1)$, hence, we assume that $\Phi$ is of uniformly lower type $p_\Phi$ such that $n/(n+1)<p_\Phi<i(\Phi)$, that is, there exists a constant $C_{p}\in(1,\infty)$ such that
\begin{align}\label{eq-3.42}
\Phi(x,\theta t)\leq C_{p}{\theta}^{p_\Phi}\Phi(x,t)
\quad \text{for all} \ x\in\rn, \  t\geq 0 \ \text{and} \ 0<\theta\leq 1.
\end{align}
Let $C_0$ be as in Lemma \ref{prop-1} and  $\theta_0=\lf(2C_{p}(C_0+1)\r)^{-1/p_\Phi}$. Then $\theta_0\in(0,1)$. By \eqref{eq-3.42} and Lemma \ref{prop-1}, it holds that
\begin{align*}
\int_{\rn}\Phi(x,\theta_0c_*|fg|)\,dx&\leq C_{p}{\theta_0}^{p_\Phi}\int_{\rn}\Phi(x,c_*|fg|)\,dx\\
&< C_{p}{\theta_0}^{p_\Phi}C_0\\
&<1.
\end{align*}
Therefore, the proof of \eqref{eq-3.47} is completed.

\medskip

{\it Step 2: For any $f\in L^\varphi(\mathbb R^n)$ and $g\in\mathrm{BMO}_{\varphi}(\rn)$, we show that
\begin{align}\label{eq-3.49}
\lf\|fg\r\|_{L^\Phi(\mathbb R^n)}\leq C_*\|f\|_{L^\varphi(\mathbb R^n)}\|g\|_{\mathrm{BMO}_{\varphi}^{+}(\rn)}.
\end{align}}
By $f\in L^\varphi(\mathbb R^n)$ and Lemma \ref{f-finite}, we obtain that $f$ is finite almost everywhere. Let $\tilde{f}$ be as in Remark \ref{f-finite-1}. Then $\tilde{f}$ is finite everywhere with $\|\tilde{f}\|_{L^\varphi(\mathbb R^n)}=\|f\|_{L^\varphi(\mathbb R^n)}$ and $\|\tilde{f}g\|_{L^\Phi(\mathbb R^n)}=\|fg\|_{L^\Phi(\mathbb R^n)}$.
Denote
$\alpha=\|\tilde{f}\|_{L^\varphi(\mathbb R^n)}=\|f\|_{L^\varphi(\mathbb R^n)}$ and $\beta=\|g\|_{\mathrm{BMO}_\varphi^+(\mathbb R^n)}$.
Fix $F>\alpha$ and $G>\beta$, and set
$$\mathcal{I}_{\tilde{f},\,\varphi}=\lf\{\lambda>0:\,\int_{\rn}\varphi(|\tilde{f}(x)|/\lambda)\,dx\leq 1\r\}.$$
Then $F>\alpha=\inf\mathcal{I}_{\tilde{f},\,\varphi}$, which implies that there exists a $\lambda_F\in \mathcal{I}_{\tilde{f},\,\varphi}$ satisfying $\alpha\leq\lambda_F<F$.
By the non-decreasing property of $\varphi$ and $\lambda_F<F$, we obtain
$$\int_{\rn}
\varphi\left(|\tilde{f}(x)|/F\right)\,dx
\leq \int_{\mathbb R^n}\varphi\left(|\tilde{f}(x)|/\lambda_F\right)\,dx\leq 1.$$
Moreover, for any $g\neq 0$, we have
$$\|g/G\|_{\mathrm{BMO}^{+}_\varphi(\mathbb R^n)}=\|g\|_{\mathrm{BMO}^{+}_\varphi(\mathbb R^n)}/G=\beta/G<1.$$
Based on the two inequalities above, according to {\it Step 1}, we see that
there exists a constant $C_*$ such that
\begin{align*}
\lf\|\frac{\tilde{f}g}{FG}\r\|_{L^\Phi(\mathbb R^n)}\leq C_*,
\end{align*}
hence
\begin{align*}
\lf\|fg\r\|_{L^\Phi(\mathbb R^n)}=\lf\|\tilde{f}g\r\|_{L^\Phi(\mathbb R^n)}\leq C_*FG.
\end{align*}
Finally, taking $F_m=\alpha+\frac1m$ and $G_m=\beta+\frac1m$ with positive integer $m$,  we have
$$\lf\|\tilde{f}g\r\|_{L^\Phi(\mathbb R^n)}=\lf\|fg\r\|_{L^\Phi(\mathbb R^n)}\leq C_*\lf(\alpha+\frac1m\r)\lf(\beta+\frac1m\r).$$
Letting $m\rightarrow\infty$, we immediately obtain \eqref{eq-3.49}.
This ends the proof of Proposition \ref{Pro-3.7}.
\end{proof}

\section{Wavelet Decomposition and Bilinear Estimates}\label{s4}

In this section, we prove Theorem \ref{theorem-Phi-1} by using a wavelet
decomposition associated with a multiresolution analysis.
We first introduce the multiresolution analysis and the
properties of wavelet system in Subsection \ref{s4.1}, then decompose the product into four bilinear terms and establish the
boundedness of the corresponding bilinear operators in Subsection \ref{s4.2}, and finally
complete the proof of Theorem \ref{theorem-Phi-1} in Subsection \ref{s4.3}.

\subsection{Multiresolution analysis}\label{s4.1}

We recall the definition of multiresolution analysis (for short, $\mathrm{MRA}$) and the
properties of associated wavelet system used in the proof.

\begin{definition}\label{def:wavelet-mra}
An increasing sequence of closed linear subspaces of \(L^2(\mathbb{R}^n)\),
denoted by $(V_j)_{j\in\mathbb{Z}}$, is called a multiresolution analysis
if it satisfies the following properties:
\begin{enumerate}
\item[\rm (a)]$\cap_{j\in\zz}V_{j}=\{0\}$ and $\overline{\cup_{j\in\zz}V_{j}}=L^{2}(\mathbb{R}^{n})$, where $0$ denotes the zero element of $L^{2}(\mathbb{R}^{n})$;
\item[\rm (b)]for any $f\in L^{2}(\mathbb{R}^{n})$ and $j\in\zz$, $f(\cdot)\in V_{j}$ if and only if $f(2\,\cdot)\in V_{j+1}$;
\item[\rm (c)]for any $l\in\mathbb{Z}^{n}$ and $f\in L^{2}(\mathbb{R}^{n})$, $f(\cdot)\in V_{0}$ if and only if $f(\cdot-l)\in V_{0}$;
\item[\rm (d)]there exists a function $\phi\in L^{2}(\mathbb{R}^{n})$  (called {scaling function} or {father wavelet}) such that
$\{\phi(\cdot-m)\}_{m\in\mathbb{Z}^{n}}$ is a Riesz basis of $V_{0}$. In particular, for every finitely supported scalar sequence $\{\alpha_{m}\}_{m\in\mathbb{Z}^{n}}$,
$$\left\|\sum_{m\in\mathbb{Z}^{n}}\alpha_{m}\phi(\cdot-m)\right\|_{L^{2}(\mathbb{R}^{n})}
\approx\left(\sum_{m\in\mathbb{Z}^{n}}|\alpha_{m}|^{2}\right)^{1/2}.$$
\end{enumerate}
\end{definition}

For a linear subspace $V$ of a Hilbert space $H$, write
$$V^\perp
=\{h\in H:\langle h,v\rangle_H=0
\text{ for every }v\in V\}.$$
Given an MRA $\{V_j\}_{j\in\mathbb Z}$, its detail spaces
are defined by
$W_j=V_{j+1}\cap V_j^\perp.$
The orthogonal splitting $V_{j+1}=V_j\oplus W_j$, together
with the density and intersection conditions above, gives
$$V_{j+1}=\bigoplus_{i\le j}W_i
\quad \text{and} \quad
L^2(\mathbb R^n)=\bigoplus_{i\in\mathbb Z}W_i.$$

Let
$E=\{0, 1\}^{n}\setminus\{\overbrace{(0, \dots , 0)}^{n ~ \text{times}}\}$
and $\mathcal{D}$ be the class of all dyadic cubes
$$I_{j,k}=2^{-j}\bigl(k+[0,1]^n\bigr)\quad\text{for any}
\ j\in\mathbb Z \ \text{and}\ k\in\mathbb Z^n.$$
For $I\in\mathcal D$, let $\ell_I$ denote its side length.
Let $\varphi$ be a growth function.
Choose an integer $d\in\mathbb N$. According to \cite[Sections~3.8 and 3.9]{M92},
we fix an orthonormal MRA equipped with real-valued,
compactly supported father $\{\phi_I\}_{I\in\mathcal D}$ and mother wavelets $\{\psi_I^\lambda\}_{I\in\mathcal D,\lambda\in E}$ with the following properties.
\begin{enumerate}
\item[(P1)]
$\{\psi_I^\lambda\}_{I\in\mathcal D,\lambda\in E}$
forms an orthonormal basis of $L^2(\mathbb R^n)$;

\item[(P2)]
there exists a constant $c>1$ such that
$$\operatorname{supp}\phi_I\subset cI,
\qquad
\operatorname{supp}\psi_I^\lambda\subset cI $$
for all $I\in\mathcal D$ and $\lambda\in E$.
Here $cI$ has the same center as $I$ and its side length is
$c\ell_I$;

\item[(P3)]
for every multi-index $\alpha$ with $|\alpha|\leq d$, there exists a constant $C\in(0,\infty)$ such that
$$|D^\alpha\phi_I(x)|+|D^\alpha\psi_I^\lambda(x)|\le C\ell_I^{-n/2-|\alpha|}$$
holds uniformly for all $I\in\mathcal D$, $\lambda\in E$ and $x\in\mathbb R^n$, where $\ell_{I}$ denotes the side length of the dyadic cube $I$;

\item[(P4)]
for every $I\in\mathcal D$, every $\lambda\in E$, and every
multi-index $\nu$ satisfying $|\nu|\le d$, the mother wavelet
$\psi_I^\lambda$ satisfies
$$\int_{\mathbb R^n} x^\nu \psi_I^\lambda(x)\,dx = 0.$$
The scaling function $\phi_I$ satisfies
$$\int_{\mathbb R^n} \phi_I(x)\,dx \neq 0
\quad\text{for every } I\in\mathcal D.$$

\item[(P5)]
for any $\lambda\in E$ and any $I, I'\in \mathcal D$
$$\int_{\mathbb R^n}\psi_I^\lambda(x)\phi_{I'}(x)\,dx=0
\quad\text{whenever }\ |I|\leq|I'|.$$
\end{enumerate}

The constants in $\rm{(P2)}$ and $\rm{(P3)}$ may depend on $d$ and the
chosen wavelet system (see \cite{D88} or \cite[p. 96]{M92}).
Only finite smoothness is required here. Indeed, already
in dimension one, compact support and infinite
differentiability cannot both be imposed on an orthonormal wavelet basis, see
\cite[Theorem~3.8]{HW96}. The orthonormal basis in $\rm{(P1)}$ yields, for every
$f\in L^2(\mathbb R^n)$,
\begin{align*}
f=\sum_{I\in\mathcal D}\sum_{\lambda\in E}
\langle f,\psi_I^\lambda\rangle\psi_I^\lambda,
\end{align*}
where the series converges in $L^2(\mathbb R^n)$.
We say that $f$ has a finite wavelet expansion when
$$\{(I,\lambda)\in\mathcal D\times E:
\langle f,\psi_I^\lambda\rangle\ne0\}$$
is a finite set.

\subsection{Bilinear decomposition and boundedness}\label{s4.2}
We decompose the product into four bilinear terms and establish
the boundedness estimates needed for Theorem \ref{theorem-Phi-1}.

Let $P_j$ and $Q_j$ denote the orthogonal projections onto
$V_j$ and $W_j$, respectively. Their basis representations
are
$$P_jf=\sum_{\substack{I\in\mathcal D\\|I|=2^{-jn}}}
\langle f,\phi_I\rangle\phi_I
\quad\text{and}\quad
Q_jf=
\sum_{\substack{I\in\mathcal D\\|I|=2^{-jn}}}\sum_{\lambda\in E}
\langle f,\psi_I^\lambda\rangle\psi_I^\lambda.$$
Suppose that $f,g\in L^2(\mathbb R^n)$ both have finite
wavelet expansions.
Telescoping the products $(P_jf)(P_jg)$ over the scales, we obtain
$$
fg
=
\sum_{j\in\mathbb Z}(P_jf)(Q_jg)
+
\sum_{j\in\mathbb Z}(Q_jf)(P_jg)
+
\sum_{j\in\mathbb Z}(Q_jf)(Q_jg)
\quad\text{in }L^1(\mathbb R^n).
$$
Expanding these terms in the corresponding bases and
separating the diagonal contribution in the last sum
gives
\begin{align*}
fg=\sum_{i=1}^{4}\Pi_i(f,g)
\quad\text{in }L^1(\mathbb R^n),
\end{align*}
where
\begin{align}\label{eq5-pai-i}
\Pi_{i}(f,g)=
\begin{cases}
\dsum_{\gfz{I, \, I'\in\mathcal{D}}{|I|=|I'|}}\sum_{\lambda\in E}
\langle f,\, \phi_{I}\rangle\langle g,\, \psi^{\lambda}_{I'}\rangle\phi_{I}\psi^{\lambda}_{I'}
 &\quad \text{as}\ \  i=1;\\
 \dsum_{\gfz{I, \, I'\in\mathcal{D}}{|I|=|I'|}}\sum_{\lambda\in E}
\langle f,\, \psi^{\lambda}_{I}\rangle\langle g,\, \phi_{I'}\rangle\psi^{\lambda}_{I}\phi_{I'}
 &\quad \text{as}\ \  i=2;\\
 \dsum_{\gfz{I, \, I'\in\mathcal{D}}{|I|=|I'|}}
\sum_{\gfz{\lambda,\lambda'\in E}{(I,\lambda)\neq(I',\lambda')}}
\langle f,\, \psi^{\lambda}_{I}\rangle\langle g,\, \psi^{\lambda'}_{I'}\rangle
\psi^{\lambda}_{I} \psi^{\lambda'}_{I'}
 &\quad \text{as}\ \  i=3;\\
\dsum_{I\in\mathcal{D}}\sum_{\lambda\in E}
\langle f,\, \psi^{\lambda}_{I}\rangle\langle g,\, \psi^{\lambda}_{I}\rangle
(\psi^{\lambda}_{I})^{2}
&\quad \text{as}\ \  i=4.
\end{cases}
\end{align}

%

We recall the atomic decomposition theory for Musielak-Orlicz-Hardy spaces developed by \cite{Ky-2014}.
\begin{definition}
Let $q\in[1,\infty]$ and $\varphi$ be a growth function.
For any ball $B\subset\rn$, the space $L^{q}_{\varphi}(B)$ is defined as the collection
\begin{align*}
L^{q}_{\varphi}(B)=\lf\{f \ \text{is Lebesgue measurable on}\ B: \|f\|_{L^{q}_{\varphi}(B)}<\infty\r\},
\end{align*}
where the norm $\|f\|_{L^{q}_{\varphi}(B)}$ is given by
\begin{align*}
\|f\|_{L^{q}_{\varphi}(B)}=
\begin{cases}
\dsup_{t\in(0, \infty)}\left(\frac{\int_{B}|f(x)|^{q}\varphi(x, t)\,dx}{\int_{B}\varphi(x, t)\,dx}\right)^{1/q}  &\text{as}\ \  1\leq q<\infty;\\
\mathop{\mathrm{ess\,sup}}\limits_{x\in B}|f(x)|  &\text{as}\ \ q=\infty.
\end{cases}
\end{align*}
\end{definition}

\begin{definition}
Let $\varphi: [0,\infty)\rightarrow [0,\infty)$ be a growth function. A Lebesgue measurable function $a$ on $\rn$ is called a $(\varphi, \infty, 0)$-atom if it satisfies
\begin{enumerate}
\item[\rm (i)] $a$ is supported on a ball $B\subset\rn$;
\item[\rm (ii)] $\left\|a\right\|_{L^{\infty}_{\varphi}(B)}\leq\left\|{\mathbf 1}_{B}\right\|^{-1}_{L^{\varphi}(\rn)}$;
\item[\rm (iii)] $\int_{\mathbb{R}^{n}}a(x)\,dx=0$.
\end{enumerate}
\end{definition}

\begin{lemma}\label{M_0-2}
Let $\varphi: [0,\infty)\rightarrow [0,\infty)$ be a growth function with critical lower type
$$i(\varphi)>n/(n+1).$$
If $g\in \mathrm{BMO}_{\varphi}(\rn)$ and $a$ is a $(\varphi,\infty,0)$-atom supported on a ball $B\subset \rn$, then
\begin{align*}
\|(g-g_B)\mathfrak{M}(a)\|_{L^1(\rn)}\leq C\|g\|_{\mathrm{BMO}_{\varphi}(\rn)},
\end{align*}
where $\mathfrak{M}$ is as in \eqref{eqM-1.7} and $C$ is a positive constant independent of $a$, $g$ and $B$.
\end{lemma}
\begin{proof}
Let $a$ be a $(\varphi,\infty,0)$-atom supported on a ball $B\subset \rn$. Then
$\|a\|_{L^{\infty}(\rn)}\leq \|\mathbf{1}_B\|_{L^{\varphi}(\rn)}^{-1}$.
From this and \cite[Definition~5.4 and Lemma~5.6]{F-L2024}, it follows that
\begin{align*}
\|(g-g_B)\mathfrak{M}(a)\|_{L^1(\rn)}
\ls \|a\|_{L^{\infty}(\rn)}\|\mathbf{1}_B\|_{L^{\varphi}(\rn)}
\|g\|_{\mathrm{BMO}_{\varphi}(\rn)}
\ls \|g\|_{\mathrm{BMO}_{\varphi}(\rn)},
\end{align*}
which implies the desired conclusion.
\end{proof}

To show Proposition \ref{Pi2-prop5.1}, we recall the following lemmas, which follow from
\cite[Lemmas~4.1 and 5.1]{Ky-2014} and \cite[Propositions~3.14, 3.16 and 3.17]{F-L2024}.

\begin{lemma}\label{varphi-sanjiao-ine-1}
Let $\varphi$ be a growth function. Then there exists a positive constant $C_{0}$ such that
\begin{align*}
\varphi\lf(x,\sum_{j=1}^{\infty}t_j\r)\leq C_0\sum_{j=1}^{\infty}\varphi(x, t_j)
\quad \text{for} \ x\in\rn, t_j\in [0,\infty) \ \text{with} \ j\in\nn.
\end{align*}
\end{lemma}

\begin{lemma}[\cite{Ky-2014}]\label{pro2-2}
Let $\varphi$ be a growth function and $(\varphi,\,\infty,\,0)$ be an admissible triple.
Assume that $\mathfrak{M}$ is as in Definition \ref{Musielak-Orlicz-3}.
If $b$ is a constant multiple of a $(\varphi,\,\infty,\,0)$-atom supported on a ball $B\subset\rn$, then there exists a positive constant $C_{1}>0$ independent of $b$ and $B$ such that
\begin{align*}
\int_{\rn}\varphi\lf(x,\mathfrak{M}(b)(x)\r)\,dx\leq C_{1}\varphi\lf(B,\,\|b\|_{L^{\infty}_{\varphi}(B)}\r)
=:C_{1}\int_{B}\varphi(x,\,\|b\|_{L^{\infty}_{\varphi}(B)})\,dx.
\end{align*}
\end{lemma}

\begin{lemma}\label{Pi-i-134}
Let $\varphi: [0,\infty)\rightarrow [0,\infty)$ be a growth function satisfying $n/(n+1)<i(\varphi)\leq I(\varphi)\leq 1$ and $\Pi_j$ be as in \eqref{eq5-pai-i} with $j\in\{1,\,3,\,4\}$. Then the following conclusions hold:
\begin{enumerate}
\item[\rm (i)] the operators $\Pi_1$ and $\Pi_3$ extend to bounded bilinear operators from $H^{\varphi}(\mathbb{R}^{n})\times\mathrm{BMO}_{\varphi}(\rn)$ to $H^{1}(\mathbb{R}^{n})$;

\item[\rm (ii)]
the operator $\Pi_4$ extends to a bounded bilinear operator from $H^{\varphi}(\mathbb{R}^{n})\times\mathrm{BMO}_{\varphi}(\rn)$ to $L^{1}(\mathbb{R}^{n})$.
\end{enumerate}
\end{lemma}

\begin{proposition}\label{Pi2-prop5.1}
Let $\varphi$ be as in Theorem \ref{theorem-Phi-1}. Associated to $\varphi$, define $\Phi$ as in
\eqref{eq1.10}. Then the operator $\Pi_2$ defined in \eqref{eq5-pai-i} can be extended to a bilinear operator bounded from $H^{\varphi}(\mathbb{R}^{n})\times\mathrm{BMO}_{\varphi}(\rn)$ to $H^{\Phi}(\mathbb{R}^{n})$, that is, for $f\in H^{\varphi}(\rn)$ and $g\in\mathrm{BMO}_{\varphi}(\rn)$,
$$\|\Pi_2(f,g)\|_{H^\Phi(\rn)}
\ls\|f\|_{H^\varphi(\rn)}\,\|g\|_{\mathrm{BMO}_{\varphi}^{+}(\rn)}.$$
\end{proposition}
\begin{proof}
The desired estimate is immediate if $f=0$ or $g=0$.
Hence, we below assume that
$$\|f\|_{H^\varphi(\mathbb R^n)}>0
\quad\text{and}\quad\|g\|_{\mathrm{BMO}_{\varphi}^{+}(\mathbb R^n)}>0.$$

First, we consider the case when $f$ has a finite wavelet expansion. By $f$ is continuous, compactly supported, and has integral zero,
we use \cite[Theorem~3.4]{Ky-2014} to write $f=\sum_{\nu=1}^N a_\nu$,
where each $a_\nu$ is a multiple of a $(\varphi,\infty,0)$-atom
supported in a ball $B(x_\nu,r_\nu)$ and, for some
$\tau\lesssim\|f\|_{H^\varphi(\mathbb R^n)}$,
$$\sum_{\nu=1}^N |B(x_\nu,r_\nu)|\varphi\left(\frac{\|a_\nu\|_{L^\infty(\mathbb R^n)}}{\tau}\right)\leq1.$$
The convergence condition in \cite[Theorem~3.4]{Ky-2014} follows from the
independence of $\varphi$ from the spatial variable. For each $\nu$,
choose $k_\nu\in\mathbb Z$ such that $2^{-k_\nu-1}<r_\nu\leq2^{-k_\nu}$.
Choose integers $J_-<J_+$ such that $J_-\leq k_\nu\leq J_+$ for all
$\nu$ and $f=(P_{J_+}-P_{J_-})f$. Then
$$(P_{J_+}-P_{J_-})a_\nu=(P_{J_+}-P_{k_\nu})a_\nu+\sum_{j=J_-}^{k_\nu-1}\Delta_j a_\nu.$$
By property (P2) and property (P3), the first term is supported in a cube of side length
comparable to $r_\nu$ and has $L^\infty(\mathbb R^n)$ norm at most
$C\|a_\nu\|_{L^\infty(\mathbb R^n)}$. For $j<k_\nu$, the cancellation
of $a_\nu$ allows us to subtract $\psi_I^\lambda(x_\nu)$ in each
wavelet coefficient. By property (P2) and property (P3), we then obtain
$$\|\Delta_j a_\nu\|_{L^\infty(\mathbb R^n)} \lesssim (2^j r_\nu)^{n+1}\|a_\nu\|_{L^\infty(\mathbb R^n)}.$$
The supporting cube of $\Delta_j a_\nu$ has side length comparable to
$2^{-j}$. In both cases, the supporting cube may be chosen to contain
every dyadic cube corresponding to a nonzero wavelet coefficient of
the block. Let $\varphi$ be of lower type $p$ with
$n/(n+1)<p<i(\varphi)$. Then the total modular contribution of these
blocks at $\tau$ is bounded by
$$ C|B(x_\nu,r_\nu)|\varphi\left(\frac{\|a_\nu\|_{L^\infty(\mathbb R^n)}}{\tau}\right)\left[1+\sum_{j=J_-}^{k_\nu-1}(2^j r_\nu)^{(n+1)p-n}\right]\ls |B(x_\nu,r_\nu)|\varphi\left(\frac{\|a_\nu\|_{L^\infty(\mathbb R^n)}}{\tau}\right).$$
Relabel the nonzero blocks as $\{b_l\}_{l=1}^L$ and their supporting
cubes as $\{R_l\}_{l=1}^L$. Thus $f=\sum_{l=1}^L b_l$, where each
$b_l$ is a multiple of a $(\varphi,\infty,0)$-atom supported in $R_l$
and has a finite wavelet expansion. Summing the above estimates and
increasing $\tau$ by a fixed factor, we obtain
\begin{align}\label{eq4.20}
\Lambda_\infty(\{b_{l}\}_{l=1}^{L})
&=\inf\left\{\lambda>0: \ \sum_{l=1}^{L} |R_{l}|\varphi\left( \frac{\|b_{l}\|_{L^\infty_{\varphi}(R_{l})}}{\lambda}\right)\leq1\right\}\ls \|f\|_{H^{\varphi}(\mathbb{R}^{n})}.
\end{align}

Suppose that $c\in(1,\infty)$ is the positive constant appearing in property (P2) and $\eta_l$ is a smooth cut-off function satisfying $\supp{\eta_l}\subset 9cR_{l}$ and $\eta_l\equiv 1$ on $5cR_{l}$. Choose a ball $B_l$ concentric with $R_l$ such that $9cR_l\subset B_l$ and $|B_l|\approx |R_l|$ (see \cite[p. 49]{F-L2024}).
By \cite[p. 48]{F-L2024}, the bilinearity of $\Pi_2$ and $P_{B_l,0}g=g_{B_l}$, we see that
$$\Pi_2(b_l, g)=\Pi_{2}(b_{l}, \eta_{l} g)
=\Pi_{2}(b_{l}, \eta_{l} [g-g_{B_l}])+\Pi_{2}(b_{l}, \eta_{l} g_{B_l})
=\Pi_{2}(b_{l}, \eta_{l} [g-g_{B_l}])+b_{l}g_{B_l}.$$
Therefore,
$$\Pi_2(f, g)=\sum_{l=1}^{L}\Pi_{2}(b_{l}, \eta_{l} [g-g_{B_l}])+\sum_{l=1}^{L}b_{l}g_{B_l}.
$$
To complete the proof of Proposition \ref{Pi2-prop5.1}, we write
\begin{align*}
\|\Pi_{2}(f,g)\|_{H^{\Phi}(\rn)}
\ls\lf\|\sum_{l=1}^{L}\Pi_{2}(b_{l}, \eta_{l} [g-g_{B_l}])\r\|_{H^{\Phi}(\rn)}+\lf\|\sum_{l=1}^{L}b_{l}g_{B_l}\r\|_{H^{\Phi}(\rn)}
=:Z_1+Z_2.
\end{align*}
The proof of \cite[(3.24)]{F-L2024} uses upper type $1$ and remains valid at $I(\varphi)=1$. It yields
\begin{align*}
\int_{\rn}\Phi\lf(x,\, \frac{\mathfrak{M}(\Pi_{2}(b_{l}, \eta_{l} [g-g_{B_l}]))}{\|f\|_{H^{\varphi}(\mathbb{R}^{n})}\|g\|_{\mathrm{BMO}^{+}_{\varphi}(\rn)}}\r)\,dx
\ls
|B_l|\varphi\lf(\frac{\|b_l\|_{L^{\infty}(\rn)}}{\|f\|_{H^{\varphi}(\rn)}}\r).
\end{align*}
This, along with Lemma \ref{varphi-sanjiao-ine-1}, \eqref{eq4.20} and $|B_l|\approx |R_l|$, yields
\begin{align}\label{ine-Z-1}
\int_{\rn}\Phi\lf(x,\, \frac{\mathfrak{M}(\sum_{l=1}^{L}\Pi_{2}(b_{l}, \eta_{l} [g-g_{B_l}]))}{\|f\|_{H^{\varphi}(\mathbb{R}^{n})}\|g\|_{\mathrm{BMO}^{+}_{\varphi}(\rn)}}\r)\,dx
&\leq \int_{\rn}\Phi\lf(x,\, \frac{\sum_{l=1}^{L}\mathfrak{M}(\Pi_{2}(b_{l}, \eta_{l} [g-g_{B_l}]))}{\|f\|_{H^{\varphi}(\mathbb{R}^{n})}\|g\|_{\mathrm{BMO}^{+}_{\varphi}(\rn)}}\r)\,dx\\
&\ls \sum_{l=1}^{L}\int_{\rn}\Phi\lf(x,\, \frac{\mathfrak{M}(\Pi_{2}(b_{l}, \eta_{l} [g-g_{B_l}]))}{\|f\|_{H^{\varphi}(\mathbb{R}^{n})}\|g\|_{\mathrm{BMO}^{+}_{\varphi}(\rn)}}\r)\,dx\notag\\
&\ls
\sum_{l=1}^{L}|B_l|\varphi\lf(\frac{\|b_l\|_{L^{\infty}(\rn)}}{\|f\|_{H^{\varphi}(\rn)}}\r)\notag\\
&\ls 1,\notag
\end{align}
which implies
\begin{align*}
Z_1=\lf\|\mathfrak{M}\lf(\sum_{l=1}^{L}\Pi_{2}(b_{l}, \eta_{l} [g-g_{B_l}])\r)\r\|_{L^{\Phi}(\rn)}
\ls \|f\|_{H^{\varphi}(\mathbb{R}^{n})}\|g\|_{\mathrm{BMO}^{+}_{\varphi}(\rn)}.
\end{align*}

Next, we estimate $Z_2$.
From the definition of $H^{\Phi}(\rn)$ norm, it follows that
\begin{align*}
Z_2
=\lf\|\mathfrak{M}\lf(\sum_{l=1}^{L}b_{l}g_{B_l}\r)\r\|_{L^{\Phi}(\rn)}
&\leq\lf\|\sum_{l=1}^{L}|g_{B_l}|\mathfrak{M}(b_l)\r\|_{L^{\Phi}(\rn)}\\
&\ls\lf\||g|\sum_{l=1}^{L}\mathfrak{M}(b_l)\r\|_{L^{\Phi}(\rn)}
+\lf\|\sum_{l=1}^{L}|g-g_{B_l}|\mathfrak{M}(b_l)\r\|_{L^{\Phi}(\rn)}\\
&=: M_1+M_2.
\end{align*}

To consider $M_1$, we assume that $D_1\geq 1$ is a constant to be determined.
Suppose that $\varphi$ is of lower type $p\in(n/(n+1),i(\varphi)]$.
Then there exists a constant $C_p$ such that
$$\varphi\lf(\frac{\sum_{l=1}^{L}\mathfrak{M}(b_l)(x)}
{D_1\|f\|_{H^{\varphi}(\mathbb{R}^{n})}}\r)\leq C_pD_1^{-p}\varphi\lf(\frac{\sum_{l=1}^{L}\mathfrak{M}(b_l)(x)}
{\|f\|_{H^{\varphi}(\mathbb{R}^{n})}}\r).$$
By Lemma \ref{varphi-sanjiao-ine-1} and Lemma \ref{pro2-2}, we find that there exist positive constants $C_0$ and $C_1$ such that
\begin{align*}
\int_{\rn} \varphi\lf(\frac{\sum_{l=1}^{L}\mathfrak{M}(b_l)(x)}
{D_1\|f\|_{H^{\varphi}(\mathbb{R}^{n})}}\r)\,dx
&\leq C_pD_1^{-p}\int_{\rn} \varphi\lf(\frac{\sum_{l=1}^{L}\mathfrak{M}(b_l)(x)}
{\|f\|_{H^{\varphi}(\mathbb{R}^{n})}}\r)\,dx\\
&\leq C_pD_1^{-p}C_0\sum_{l=1}^{L}\int_{\rn} \varphi\lf(\frac{\mathfrak{M}(b_l)(x)}{\|f\|_{H^{\varphi}(\mathbb{R}^{n})}}\r)\,dx\\
&\leq C_pD_1^{-p}C_0C_1\sum_{l=1}^{L}\int_{B_l}\varphi
\lf(\frac{\|b_l\|_{L^{\infty}(\rn)}}{\|f\|_{H^{\varphi}(\mathbb{R}^{n})}}\r)\,dx.
\end{align*}
Further, by \eqref{eq4.20} and $|B_l|\approx |R_l|$,
it follows that there exists a positive constant $C_2$ such that
$$\sum_{l=1}^{L}\int_{B_l}\varphi
\lf(\frac{\|b_l\|_{L^{\infty}(\rn)}}{\|f\|_{H^{\varphi}(\mathbb{R}^{n})}}\r)\,dx
=\sum_{l=1}^{L}|B_l|\varphi
\lf(\frac{\|b_l\|_{L^{\infty}(\rn)}}{\|f\|_{H^{\varphi}(\mathbb{R}^{n})}}\r)
\leq C_2.$$
Thus, we take $D_1=\max\{1,\, (C_pC_0C_1C_2)^{1/p}\}$ and obtain
\begin{align}\label{eq-C1CC2}
\int_{\rn} \varphi\lf(\frac{\sum_{l=1}^{L}\mathfrak{M}(b_l)(x)}
{D_1\|f\|_{H^{\varphi}(\mathbb{R}^{n})}}\r)\,dx
\leq D_1^{-p}C_pC_0C_1C_2
\leq 1,
\end{align}
which implies
\begin{align*}
\lf\|\sum_{l=1}^{L}\mathfrak{M}(b_l)\r\|_{L^{\varphi}(\rn)}\ls \|f\|_{H^{\varphi}(\mathbb{R}^{n})}.
\end{align*}
From this and Proposition \ref{Pro-3.7}, it follows that
\begin{align*}
M_1
\ls \lf\|\sum_{l=1}^{L}\mathfrak{M}(b_l)\r\|_{L^{\varphi}(\rn)}\|g\|_{\mathrm{BMO}^{+}_{\varphi}(\rn)}
\ls \|f\|_{H^{\varphi}(\mathbb{R}^{n})}\|g\|_{\mathrm{BMO}^{+}_{\varphi}(\rn)}.
\end{align*}

Below, we estimate $M_2$. Omitting the zero terms, let $\lambda_l=\|b_l\|_{L^{\infty}(\rn)}\|\mathbf{1}_{B_l}\|_{L^{\varphi}(\rn)}$ and
$a_l= b_l/\lambda_l.$
It is easy to see that every $a_l$ is a $(\varphi,\infty,0)$-atom.
By $\Phi(x,t)\leq t$ and Lemma \ref{M_0-2}, we have
\begin{align*}
M_2
=\lf\|\sum_{l=1}^{L}|g-g_{B_l}|\mathfrak{M}(b_l)\r\|_{L^{\Phi}(\rn)}
\leq \sum_{l=1}^{L}|\lambda_l|\lf\||g-g_{B_l}|\mathfrak{M}(a_l)\r\|_{L^{1}(\rn)}
\ls \sum_{l=1}^{L}|\lambda_l|\|g\|_{\mathrm{BMO}_{\varphi}(\rn)}.
\end{align*}
If we claim that
\begin{align}\label{lambda-l}
\sum_{l=1}^{L}\lambda_l\ls \|f\|_{H^{\varphi}(\mathbb{R}^{n})},
\end{align}
then
\begin{align*}
M_2
\ls \sum_{l=1}^{L}|\lambda_l|\|g\|_{\mathrm{BMO}_{\varphi}(\rn)}
\ls\|f\|_{H^{\varphi}(\mathbb{R}^{n})}\|g\|_{\mathrm{BMO}_{\varphi}(\rn)}.
\end{align*}

Combining the estimations of $\mathrm{Z_1}$, $M_1$ and $M_2$, we conclude that
$$\|\Pi_2(f, g)\|_{H^{\Phi}(\rn)}\ls Z_1+M_1+M_2\ls \|f\|_{H^{\varphi}(\mathbb{R}^{n})}\|g\|_{\mathrm{BMO}^{+}_{\varphi}(\rn)},$$
where $f\in H^{\varphi}(\mathbb{R}^{n})$ with a finite wavelet expansion and $g\in \mathrm{BMO}_{\varphi}(\rn)$.
By following the arguments in the second part of \cite[Proposition~3.14]{F-L2024}, we deduce that
$\Pi_2$ can be extended to a  bilinear operator bounded from $H^\varphi(\mathbb R^n)\times\mathrm{BMO}_{\varphi}(\rn)$ to $H^\Phi(\mathbb R^n)$.

It remains to show \eqref{lambda-l}.
We use \cite[Proposition~2.5(ii)]{F-L2024} with $q=\infty$ and $s=0$ to derive that
\begin{align}\label{lambda-3}
\sum_{l=1}^{L}\lambda_l
=\sum_{l=1}^{L}
\|b_l\|_{L^{\infty}(\rn)}\|\mathbf{1}_{B_l}\|_{L^{\varphi}(\rn)}
\ls \inf\left\{\lambda>0: \ \sum_{l=1}^{L} |B_{l}|\varphi\left( \frac{\|b_{l}\|_{L^\infty_{\varphi}(B_{l})}}{\lambda}\right)\leq1\right\}.
\end{align}
By $|B_l|\approx |R_l|$, there exists a $C_{n,c}$ such that $|B_l|\leq C_{n,c}|R_l|$. Let $D_2\geq 1$ be a constant to be determined, and take any $\lambda'$ satisfying
\begin{align}\label{lambda-2}
\lambda'\in\left\{\lambda>0: \ \sum_{l=1}^{L} |R_{l}|\varphi\left( \frac{\|b_{l}\|_{L^\infty_{\varphi}(R_{l})}}{\lambda}\right)\leq1\right\}.
\end{align}
By the fact that $\varphi$ is of lower type $p\in(n/(n+1),i(\varphi)]$, we see that there exists a positive constant $C_p\in(1,\infty)$ such that
\begin{align*}
\sum_{l=1}^{L}|B_{l}|\varphi\left(\frac{\|b_{l}\|_{L^\infty_{\varphi}(B_{l})}}{D_2\lambda'}\right)
\leq C_{n,c}C_pD_2^{-p}\sum_{l=1}^{L}|R_{l}|\varphi
\left(\frac{\|b_{l}\|_{L^\infty_{\varphi}(R_{l})}}{\lambda'}\right)&\leq C_{n,c}C_pD_2^{-p}.
\end{align*}
Thus, we take $D_2=\max\{1,\, (C_{n,c}C_p)^{1/p}\}$ and obtain
$$\sum_{l=1}^{L}|B_{l}|\varphi\left(\frac{\|b_{l}\|_{L^\infty_{\varphi}(B_{l})}}{D_2\lambda'}\right)\leq C_{n,c}C_pD_2^{-p}\leq 1,$$
which implies
\begin{align*}
\inf\left\{\lambda>0: \ \sum_{l=1}^{L} |B_{l}|\varphi\left( \frac{\|b_{l}\|_{L^\infty_{\varphi}(B_{l})}}{\lambda}\right)\leq1\right\}
\leq D_2\lambda'.
\end{align*}
Taking the infimum over all $\lambda'$ satisfying \eqref{lambda-2},
we conclude from \eqref{eq4.20} that the left-hand side is bounded
above by $D_2\Lambda_\infty(\{b_l\}_{l=1}^{L})$.
Thus we have
\begin{align*}
\sum_{l=1}^{L}\lambda_l
\ls \inf\left\{\lambda>0: \ \sum_{l=1}^{L} |B_{l}|\varphi\left(\frac{\|b_{l}\|_{L^\infty_{\varphi}(B_{l})}}{\lambda}\right)\leq1\right\}
\ls \Lambda_\infty(\{b_{l}\}_{l=1}^{L})\ls \|f\|_{H^{\varphi}(\mathbb{R}^{n})}.
\end{align*}
This implies \eqref{lambda-l}. So, the proof of Proposition \ref{Pi2-prop5.1} is completed.
\end{proof}

\subsection{Proof of Theorem \ref{theorem-Phi-1}}\label{s4.3}
To complete the proof of Theorem \ref{theorem-Phi-1}, we recall the following lemma, which comes from \cite[Corollary~2.14]{F-L2024}.

\begin{lemma}\label{f-cheng-g}
Let $\varphi$ be as in Theorem \ref{theorem-Phi-1}. For any $f\in H^\varphi(\mathbb R^n)$ and $g\in\mathrm{BMO}_{\varphi}(\rn)$, the identity
$$\langle f\times g,\zeta\rangle=\langle f,\zeta g\rangle
\quad \text{for} \ \zeta\in\mathcal S(\mathbb R^n)$$
defines a tempered distribution $f\times g$, where the pairing on the right is understood in the Hardy-Campanato duality. Moreover, for each fixed $g\in\mathrm{BMO}_{\varphi}(\rn)$, if $f_j \to f$ in $H^\varphi(\rn)$, then
$$f_j\times g\longrightarrow f\times g
\quad\text{in }\mathcal S'(\mathbb R^n).$$
\end{lemma}

\begin{proof}[\bf{Proof of Theorem \ref{theorem-Phi-1}}]
We follow the concluding approximation argument in the proof of \cite[Theorem 1.10, pp. 50-51]{F-L2024}.
Fix $f\in H^\varphi(\mathbb R^n)$ and $g\in\mathrm{BMO}_\varphi(\mathbb R^n)$.
By \cite[(3.20)]{F-L2024}, we choose a sequence $\{f_j\}_{j\in\nn}$ of finite wavelet sums such that
$$ f_j\longrightarrow f\quad\text{in }H^\varphi(\mathbb R^n).$$
From Lemma \ref{f-cheng-g}, it follows that
$$f_j\times g\longrightarrow f\times g\quad\text{in }\mathcal S'(\mathbb R^n).$$
Since $f_j$ has a finite wavelet expansion, its distributional product with $g$ agrees with the ordinary product $f_jg$. The localization argument in the proof of \cite[Theorem 1.10]{F-L2024} therefore yields
$$f_j\times g=f_jg=\sum_{i=1}^{4}\Pi_i(f_j,g)\quad\text{in }\mathcal S'(\mathbb R^n).$$

By Lemma \ref{Pi-i-134} and Proposition \ref{Pi2-prop5.1}, the terms on the right converge to $\Pi_i(f,g)$ in $H^1(\rn)$ for $i=1,3$, in $H^\Phi(\rn)$ for $i=2$, and in $L^1(\rn)$ for $i=4$. These convergences also hold in $\mathcal{S}'(\mathbb R^n)$. Passing to the limit gives
$$f\times g=\sum_{i=1}^{4}\Pi_i(f,g)\quad\text{in }\mathcal{S}'(\mathbb R^n).$$

Define
\begin{align}\label{S-1}
S(f,g):=\Pi_4(f,g)
\end{align}
and
\begin{align}\label{T-1}
T(f,g):=\Pi_1(f,g)+\Pi_2(f,g)+\Pi_3(f,g).
\end{align}
By Lemma \ref{Pi-i-134}, we have
$$\|S(f,g)\|_{L^1}
\ls
\|f\|_{H^\varphi(\rn)}\,
\|g\|_{\mathrm{BMO}_\varphi(\mathbb R^n)}.$$
Furthermore, by Lemma \ref{Pi-i-134}, Proposition \ref{Pi2-prop5.1} and the embedding
$H^1(\mathbb R^n)\hookrightarrow H^\Phi(\mathbb R^n)$
from \cite[Lemma~3.12]{F-L2024}, we see that
\begin{align*}
\|T(f,g)\|_{H^\Phi(\rn)}
&\ls
\|\Pi_1(f,g)\|_{H^1(\rn)}
+\|\Pi_2(f,g)\|_{H^\Phi(\rn)}
+\|\Pi_3(f,g)\|_{H^1(\rn)}\\
&\ls
\|f\|_{H^\varphi(\rn)}\,
\|g\|_{\mathrm{BMO}^{+}_\varphi(\mathbb R^n)}.
\end{align*}
Together with the preceding distributional identity, these estimates complete the proof of Theorem \ref{theorem-Phi-1}.
\end{proof}

\section{The proof of Theorem \ref{curl-div-1}}\label{s5}

In this section, we apply Theorem \ref{theorem-Phi-1} to derive the div-curl estimate in Theorem \ref{curl-div-1}.
To this end,
we need the following inequality from Lemma~\ref{lemma-5.3}:
\begin{align*}
\lf\|S(R_j(f),G_j)+S(f,R_j(G_j))\r\|_{{H^1}(\rn)}
\ls\sum_{I'\in\mathcal{D}}\sum_{{\lambda}'\in E}
\left[\sum_{I\in\mathcal{D}}\sum_{\lambda\in E}\lf|\langle f,\psi_I^\lambda\rangle\r|
\theta_\sigma(I,I')\right]
\lf|\langle G_j,\psi_{I'}^{\lambda'}\rangle\r|.
\end{align*}
This inequality follows from the decay of the wavelet coefficients
$\lf|\langle R_j(\psi_I^\lambda),\psi_{I'}^{\lambda'}\rangle\r|$
and the estimate for $\lf\|(\psi_I^\lambda)^2-(\psi_{I'}^{\lambda'})^2\r\|_{H^1(\mathbb R^n)}$,
see Lemmas~\ref{Lemma-5.1} and~\ref{lemma-5.2} for details.

Let $\mathbf{F}=(F_1,\dots,F_n)\in[\mathcal{S}'(\rn)]^n$.
For $\phi\in C_c^\infty(\rn)$, the convolution of $\phi$ with
$\mathbf{F}$ is defined componentwise by
$$\phi\ast\mathbf{F}
:= (\phi\ast F_1,\dots,\phi\ast F_n).$$
We write $\partial_j$ for the distributional derivative with respect
to $x_j$, so that
$$
\langle \partial_j u,\phi\rangle
= -\langle u,\partial_j\phi\rangle
\quad\text{for all }u\in\mathcal{S}'(\rn) \
\text{and} \ \phi\in C_c^\infty(\rn).$$
The divergence of $\mathbf{F}$ and the entries of its $n\times n$ curl
matrix are then given by
$$\mathrm{div}\,\mathbf{F}
:= \sum_{j=1}^n \partial_j F_j
\quad \text{and} \quad
(\mathrm{curl}\,\mathbf{F})_{i,j}
:= \partial_j F_i-\partial_i F_j
\quad (1\leq i,j\leq n).$$
For related results on div--curl estimates, see, for example,
\cite{BFG10,BGK12,CLYY18,CDS05}.
Given a growth function $\varphi\colon[0,\infty)\to[0,\infty)$,
we denote by $H^\varphi(\rn;\mathbb{R}^n)$ the space of all vector
fields $\mathbf{F}=(F_1,\dots,F_n)$ such that $F_j\in H^\varphi(\rn)$
for each $j\in\{1,\dots,n\}$. We equip this space with the quasi-norm
$$
\|\mathbf{F}\|_{H^\varphi(\rn;\mathbb{R}^n)}
:= \left(\sum_{j=1}^n \|F_j\|_{H^\varphi(\rn)}^2\right)^{1/2}.$$
The spaces $L^2(\rn;\mathbb{R}^n)$ and
$\mathrm{BMO}_\varphi(\rn;\mathbb{R}^n)$ are defined analogously.

\begin{lemma}\label{Lemma-5.1}
Let $R_{j}=\partial_j (-\Delta)^{-\frac 12}$ be the $j$th Riesz transform with $j\in\{1,\ldots,n\}$.
Let $I,I'\in\mathcal D$ have centers $x_I,x_{I'}$ and side lengths $\ell_I,\ell_{I'}$, respectively. Suppose that the real-valued mother
wavelets $\{\psi_I^\lambda\}_{I\in\mathcal D,\,\lambda\in E}$ satisfy
properties {\rm(P1)--(P5)} with $d\geq3$. Then for all $\lambda,\lambda'\in E$, the following estimates hold.
\begin{itemize}
 \item[{\rm (i)}] $\int_{\mathbb R^n}|x-x_I|^2|\psi_I^\lambda(x)|\,dx
       \ls \ell_I^{n/2+2}$.
 \item[{\rm (ii)}] $\|D^2 R_j\psi_{I'}^{\lambda'}\|_{L^\infty(\rn)}
       \ls \ell_{I'}^{-n/2-2}$.
  \item[\rm (iii)]There exists a positive constant $C$ independent of $I,I',\lambda$, and $\lambda'$, such that
  $$\left|\left\langle R_{j}\psi_{I'}^{\lambda'},\psi_I^\lambda\right\rangle\right|
  \leq C\theta(I,\,I'),$$
  where
  $$\theta(I,I')=
  \left(\frac{\min\{\ell_I,\ell_{I'}\}}{\max\{\ell_I,\ell_{I'}\}}\right)^{n/2+2}
  \left(\frac{\max\{\ell_I,\ell_{I'}\}}
  {\max\{\ell_I,\ell_{I'}\}+|x_I-x_{I'}|}\right)^{n+4}.$$
 \end{itemize}
\end{lemma}

\begin{proof}
To show (i),  by the property {\rm(P2)}, there exists a constant $C_0\geq1$, independent of
$I,I',\lambda,\lambda'$, such that
\begin{align}\label{eq:R-wavelet-support}
\operatorname{supp}\psi_I^\lambda
\subset B(x_I,C_0\ell_I)
\quad \text{and} \quad
\operatorname{supp}\psi_{I'}^{\lambda'}
\subset B(x_{I'},C_0\ell_{I'}).
\end{align}
We use the property {\rm(P3)} with $|\alpha|=0$ to obtain that
$\|\psi_I^\lambda\|_{L^\infty(\mathbb R^n)}\ls \ell_I^{-n/2}$.
From this and \eqref{eq:R-wavelet-support}, it follows that
\begin{align*}
\int_{\mathbb R^n}|x-x_I|^{2}\,|\psi_I^\lambda(x)|\,dx
\leq C_0^2\ell_I^{2}\|\psi_I^\lambda\|_{L^1(\rn)}
\ls \ell_I^{2}\|\psi_I^\lambda\|_{L^\infty(\mathbb R^n)}|B(x_I, C_0\ell_I)|
\ls \ell_I^{2+n/2}.
\end{align*}

Now, we consider (ii). For $|\alpha|=2$, since differentiation commutes with $R_j$, we have
$$
\|\partial^{\alpha}R_{j}\psi_{I'}^{\lambda'}\|_{L^\infty(\rn)}
=\|R_{j}(\partial^{\alpha}\psi_{I'}^{\lambda'})\|_{L^\infty(\rn)}
.$$
It therefore suffices to prove that
\begin{align}\label{partial_iR-1}
\|R_{j}(\partial^{\alpha}\psi_{I'}^{\lambda'})\|_{L^\infty(\rn)}
\ls \ell_{I'}^{-n/2-2}.
\end{align}
 Taking the maximum over $|\alpha| = 2$ then gives (ii).

The kernel $K_j$ is odd and satisfies $|K_j(z)|\ls |z|^{-n}$ for $z\ne0$.
Subtracting $\partial^\alpha\psi_{I'}^{\lambda'}(x)$ on the inner annulus gives
\begin{align*}
|R_{j}(\partial^{\alpha}\psi_{I'}^{\lambda'})(x)|&\leq \lim_{\epsilon\rightarrow 0}\int_{\epsilon<|z|<\ell_{I'}}|K_{j}(z)|\,|\partial^{\alpha}
\psi_{I'}^{\lambda'}(x-z)-\partial^{\alpha}\psi_{I'}^{\lambda'}(x)|\,dz\\
&\qquad+\int_{|z|\geq \ell_{I'}}|K_{j}(z)|\,|\partial^{\alpha}\psi_{I'}^{\lambda'}(x-z)|\,dz\\
&\ls \|\nabla(\partial^{\alpha}\psi_{I'}^{\lambda'})\|_{L^{\infty}(\rn)}
\int_{|z|<\ell_{I'}}|z|^{-n+1}\,dz+\ell_{I'}^{-n}
\|\partial^{\alpha}\psi_{I'}^{\lambda'}\|_{L^1(\rn)}\\
&\ls \ell_{I'}\|\nabla(\partial^{\alpha}\psi_{I'}^{\lambda'})\|_{L^{\infty}(\rn)}
+\|\partial^{\alpha}\psi_{I'}^{\lambda'}\|_{L^{\infty}(\rn)},
\end{align*}
where the last step uses \eqref{eq:R-wavelet-support}. By the property {\rm(P3)}, we have
$$\|\nabla(\partial^{\alpha}\psi_{I'}^{\lambda'})\|_{L^{\infty}(\rn)}
\leq \sqrt{n}\max_{1\leq k\leq n}\|\partial_k\partial^{\alpha}\psi_{I'}^{\lambda'}\|_{L^\infty(\rn)}\ls \ell_{I'}^{-n/2-3}$$
and
$$\|\partial^{\alpha}\psi_{I'}^{\lambda'}\|_{L^{\infty}(\rn)}\ls \ell_{I'}^{-n/2-2}.$$
Upon substitution, we obtain \eqref{partial_iR-1}.

Finally, we verify (iii). Since $R_j^*=-R_j$ on $L^2(\rn)$, interchanging
$(I,\lambda)$ and $(I',\lambda')$ preserves the absolute value of the inner
product. Thus we may assume that $\ell_I\leq\ell_{I'}$.
Let $C_1=4C_0$.  We verify (iii) by considering these two cases: $|x_I-x_{I'}|\leq C_1\max\{\ell_I,\ell_{I'}\}$ and $|x_I-x_{I'}|> C_1\max\{\ell_I,\ell_{I'}\}$.

\medskip

\emph{Case 1. $|x_I-x_{I'}|\leq C_1\max\{\ell_I,\ell_{I'}\}= 4C_0\ell_{I'}$.}
By  (i),  (ii), $\int_{\rn}\psi_I^\lambda(x)\,dx=0$ and $\int_{\rn}x\psi_I^\lambda(x)\,dx=0$, we see that
\begin{align*}
\left|\left\langle R_{j}\psi_{I'}^{\lambda'},\psi_I^\lambda\right\rangle\right|
&\leq \int_{\rn}\lf|\lf(R_j\psi_{I'}^{\lambda'}(x)-R_j\psi_{I'}^{\lambda'}(x_I)
-\nabla(R_j\psi_{I'}^{\lambda'})(x_I)\cdot(x-x_I)\r)\psi_{I}^{\lambda}(x)\r|\,dx\\
&\ls
\|D^2 R_j\psi_{I'}^{\lambda'}\|_{L^\infty(\rn)}
\int_{\rn}|x-x_I|^{2}|\psi_I^\lambda(x)|\,dx\\
&\ls
\ell_{I'}^{-n/2-2}\ell_I^{n/2+2}=\left(\frac{\ell_I}{\ell_{I'}}\right)^{n/2+2}= \left(\frac{\min\{\ell_I,\ell_{I'}\}}{\max\{\ell_I,\ell_{I'}\}}\right)^{n/2+2}.
\end{align*}
Using $|x_I-x_{I'}|\leq C_1\max\{\ell_I,\ell_{I'}\}=C_1\ell_{I'}$, we have
$$1\leq (1+C_1)^{n+4}\left(1+\frac{|x_I-x_{I'}|}{\max\{\ell_I,\ell_{I'}\}}\right)^{-n-4},$$
and hence, (iii) holds under the case $|x_I-x_{I'}|\leq C_1\max\{\ell_I,\ell_{I'}\}= 4C_0\ell_{I'}$.

\medskip

\emph{Case 2. $|x_I-x_{I'}|> C_1\max\{\ell_I,\ell_{I'}\}=4C_0\ell_{I'}>0$.}
For any $x\in\operatorname{supp}\psi_I^\lambda$ and $y\in\operatorname{supp}\psi_{I'}^{\lambda'}$,
by \eqref{eq:R-wavelet-support} and $\ell_I\leq \ell_{I'}$, we obtain
\begin{align*}
|x-y|\geq |x_I-x_{I'}|-|x-x_I|-|x_{I'}-y|
\geq |x_I-x_{I'}|-2C_0\ell_{I'}
>|x_I-x_{I'}|/2
>0.
\end{align*}
Consequently, for each $x\in\operatorname{supp}\psi_I^\lambda$,
\begin{align*}
R_j\psi_{I'}^{\lambda'}(x)
=\lim_{\epsilon\rightarrow0}\int_{|x-y|>\epsilon}
K_{j}(x-y)\psi_{I'}^{\lambda'}(y)\,dy
=\int_{\rn}K_{j}(x-y)\psi_{I'}^{\lambda'}(y)\,dy.
\end{align*}
Since the selected wavelets are real-valued, we have
\begin{align*}
\left\langle R_{j}\psi_{I'}^{\lambda'},\psi_I^\lambda\right\rangle
&=\int_{\operatorname{supp}\psi_I^\lambda}\lf(\int_{\rn}K_{j}(x-y)\psi_{I'}^{\lambda'}(y)\,dy\r)\psi_I^\lambda(x)\,dx\\
&=\int_{\rn}\int_{\rn}K_{j}(x-y)\psi_I^\lambda(x)\psi_{I'}^{\lambda'}(y)\,dy\,dx.
\end{align*}
Set $t_1=x-x_I$, $t_2=y-x_{I'}$ and $t_{I,I'}=x_I-x_{I'}$.
Here $t_i^{\mathsf T}$ denotes the transpose of the column vector $t_i$
for $i=1,2$. For $x\in\operatorname{supp}\psi_I^\lambda$,
$y\in\operatorname{supp}\psi_{I'}^{\lambda'}$ and $s,t\in[0,1]$, we have
$$|t_{I,I'}+st_1-tt_2|\geq |t_{I,I'}|-|t_1|-|t_2|\geq |t_{I,I'}|-2C_0\ell_{I'}>|t_{I,I'}|/2.$$
Applying Taylor's formula in $t_1$, we obtain
\begin{align}\label{K-j-1}
&\left\langle R_{j}\psi_{I'}^{\lambda'},\psi_I^\lambda\right\rangle\\
&\quad=\int_{\rn}\int_{\rn}K_{j}(t_{I,I'}+t_1-t_2)\psi_I^\lambda(t_1+x_I)
\psi_{I'}^{\lambda'}(t_2+x_{I'})\,dt_2\,dt_1\notag\\
&\quad=\int_{\rn}\int_{\rn}K_{j}(t_{I,I'}-t_2)\psi_I^\lambda(t_1+x_I)\psi_{I'}^{\lambda'}(t_2+x_{I'})\,dt_2\,dt_1\notag\\
&\quad\qquad+\int_{\rn}\int_{\rn}\nabla K_j(t_{I,I'}-t_2)\cdot t_1\psi_I^\lambda(t_1+x_I)\psi_{I'}^{\lambda'}(t_2+x_{I'})\,dt_2\,dt_1\notag\\
&\quad\qquad+\int_{\rn}\int_{\rn}\lf(\int_0^1(1-s)({t_1}^{\mathsf T}D^2K_j(t_{I,I'}+st_1-t_2)t_1)\,ds\r)
\psi_I^\lambda(t_1+x_I)\psi_{I'}^{\lambda'}(t_2+x_{I'})\,dt_2\,dt_1\notag\\
&\quad=\int_{\rn}\int_{\rn}\lf(\int_0^1(1-s)({t_1}^{\mathsf T}D^2K_j(t_{I,I'}+st_1-t_2)t_1)\,ds\r)
\psi_I^\lambda(t_1+x_I)\psi_{I'}^{\lambda'}(t_2+x_{I'})\,dt_2\,dt_1,\notag
\end{align}
where the last equality follows from the facts that
\begin{align}\label{xiaoshi-1}
\int_{\rn}\psi_I^\lambda(t_1+x_I)\,dt_1=\int_{\rn}\psi_I^\lambda(x)\,dx=0
\end{align}
and
\begin{align}\label{xiaoshi-2}
\int_{\rn}t_1\psi_I^\lambda(t_1+x_I)\,dt_1=\int_{\rn}(x-x_I)\psi_I^\lambda(x)\,dx=0.
\end{align}
We write $F_1(t_1,t_2)=\int_0^1(1-s){t_1}^{\mathsf T}D^2 K_j(t_{I,I'}+st_1-t_2)t_1 \,ds$ and use
Taylor's formula in $t_2$ to derive that
\begin{align}\label{F-1}
F_1(t_1,t_2)
&=F_1(t_1,0)+\nabla_{t_2}F_1(t_1,0)\cdot t_2+\int_0^1(1-t)({t_2}^{\mathsf T}D_{2}^{2}F_1(t_1,tt_2)t_2)\,dt.
\end{align}
Substituting \eqref{F-1} into \eqref{K-j-1} and using
\eqref{xiaoshi-1} and \eqref{xiaoshi-2} for $\psi_{I'}^{\lambda'}$ in the variable $t_2$, we obtain
\begin{align}\label{K-j-2}
\left\langle R_{j}\psi_{I'}^{\lambda'},\psi_I^\lambda\right\rangle
&=\int_{\rn}\int_{\rn}F_1(t_1,t_2)\psi_I^\lambda(t_1+x_I)\psi_{I'}^{\lambda'}(t_2+x_{I'})\,dt_2\,dt_1\\
&=\int_{\rn}\int_{\rn}\lf(\int_0^1(1-t)({t_2}^{\mathsf T}D_{2}^{2}F_1(t_1,tt_2)t_2)\,dt\r)\psi_I^\lambda(t_1+x_I)\psi_{I'}^{\lambda'}(t_2+x_{I'})\,dt_2\,dt_1,\notag
\end{align}
where $D_2^2F_1$ denotes the Hessian matrix of $F_1$ with respect to its second variable.

For fixed vectors $t_1$ and $t_2$, let $g(t)=F_1(t_1,tt_2)$. The chain rule gives
$$g''(t)={t_2}^{\mathsf T}D_2^2F_1(t_1,tt_2)t_2.$$
Differentiating under the
integral sign in the definition of $F_1$, we see that
$$g'(t)=-\int_0^1(1-s)D^3K_j(t_{I,I'}+st_1-tt_2)[t_1,t_1,t_2]\,ds.$$
A second differentiation with respect to $t$ introduces another minus
sign because $\frac{d}{dt}(t_{I,I'}+st_1-tt_2)=-t_2$, so the two minus signs cancel.
Since $|D^4 K_j(z)|\ls |z|^{-n-4}$ for $z\neq0$, we have
\begin{align*}
 |{t_2}^{\mathsf T}D_{2}^2 F_1(t_1,tt_2)t_2|
 &=\left|\int_0^1(1-s)D^4K_j(t_{I,I'}+st_1-tt_2)[t_1,t_1,t_2,t_2]\,ds\right|\\
 &\ls |t_1|^2|t_2|^2|t_{I,I'}|^{-n-4},
\end{align*}
where $D^4K_j(z)[t_1,t_1,t_2,t_2]$ denotes the fourth derivative of $K_j$
at $z$, regarded as a $4$-linear form and evaluated on the vectors
$t_1$, $t_1$, $t_2$, $t_2$. The four entries in the square brackets indicate the directions of the fourfold differentiation.
Using \eqref{K-j-2}, part {\rm(i)}, and the substitutions in \eqref{K-j-1}, we obtain
\begin{align*}
 &\left|\left\langle R_j\psi_{I'}^{\lambda'},\psi_I^\lambda\right\rangle\right|\\
 &\quad\ls |t_{I,I'}|^{-n-4}\int_{\rn}\int_{\rn}|t_1|^2|t_2|^2|\psi_I^\lambda(t_1+x_I)||\psi_{I'}^{\lambda'}(t_2+x_{I'})|\,dt_2\,dt_1\\
 &\quad\ls |t_{I,I'}|^{-n-4}
 \int_{\rn}|x-x_I|^2|\psi_I^\lambda(x)|\,dx
 \int_{\rn}|y-x_{I'}|^2|\psi_{I'}^{\lambda'}(y)|\,dy\\
 &\quad\ls \ell_I^{n/2+2}\ell_{I'}^{n/2+2}|t_{I,I'}|^{-n-4}.
\end{align*}
This, along with $|t_{I,I'}|>4C_0\ell_{I'}$ and $\ell_I\leq\ell_{I'}$, yields (iii) under the case $|x_I-x_{I'}|> C_1\max\{\ell_I,\ell_{I'}\}=4C_0\ell_{I'}>0$.
Thus, we finish the proof of Lemma \ref{Lemma-5.1}.
\end{proof}

\begin{lemma}\label{lemma-5.2}
Assume that $\varphi: [0,\infty)\rightarrow [0,\infty)$ is a growth function satisfying $n/(n+1)<i(\varphi)\le I(\varphi)=1$.
Let $R_j=\partial_j(-\Delta)^{-1/2}$ be the $j$-th Riesz transform with $j\in\{1,\ldots,n\}$.  Suppose that the mother wavelets $\{\psi_{I}^{\lambda}\}_{I\in\mathcal{D}, \lambda\in E}$ are as in Lemma \ref{Lemma-5.1}. For any $I,I'\in\mathcal D$ satisfying $\ell_I=2^{-k}$ and $\ell_{I'}=2^{-k'}$ with $k,k'\in\mathbb Z$, we set
\begin{align}\label{theata-1}
\theta_{\sigma}(I,\,I')=2^{-|k-k'|(n/2+2-\sigma)}
\lf(\frac{\max\{2^{-k},\,2^{-k'}\}}{\max\{2^{-k},\,2^{-k'}\}+|x_I-x_{I'}|}\r)^{n+4-\sigma},
\end{align}
where $\sigma=\frac14\lf(1-n(1/i(\varphi)-1)\r)$.
Then for all $\lambda,\lambda'\in E$,
\begin{align}\label{lemma-5.2-1}
\lf|\left\langle R_{j}(\psi_{I}^{\lambda}),\psi_{I'}^{\lambda'}\right\rangle\r|
\lf\|(\psi_{I}^{\lambda})^2-(\psi_{I'}^{\lambda'})^2\r\|_{H^1(\rn)}
\ls\theta_{\sigma}(I,\,I').
\end{align}
\end{lemma}

\begin{proof}
Let $B=B(x_I,C_0\ell_I)$ and $B'=B(x_{I'},C_0\ell_{I'})$ with $\ell_I=2^{-k}$ and $\ell_{I'}=2^{-k'}$.
We denote
\begin{align}\label{m-m'-1}
\xi=C_0\bigl(\max\{\ell_I,\,\ell_{I'}\}+|x_I-x_{I'}|\bigr),\quad
m=\left\lceil\log_2\frac{\xi}{C_0\ell_I}\right\rceil\quad\text{and}\text\quad
m'=\left\lceil\log_2\frac{\xi}{C_0\ell_{I'}}\right\rceil.
\end{align}
To estimate $\lf\|(\psi_{I}^{\lambda})^2-(\psi_{I'}^{\lambda'})^2\r\|_{H^1(\rn)}$, we write
\begin{align}\label{H1-pingfang}
\big\|(\psi_I^\lambda)^2-(\psi_{I'}^{\lambda'})^2\big\|_{H^1(\rn)}
&\leq
\left\|(\psi_I^\lambda)^2-\frac{\mathbf1_B}{|B|}\right\|_{H^1(\rn)}
+\left\|\frac{\mathbf1_B}{|B|}
-\frac{\mathbf1_{2^mB}}{|2^mB|}\right\|_{H^1(\rn)}
+
\left\|\frac{\mathbf1_{2^mB}}{|2^mB|}
-\frac{\mathbf1_{2^{m'}B'}}{|2^{m'}B'|}\right\|_{H^1(\rn)}\\
&\qquad+
\left\|\frac{\mathbf1_{2^{m'}B'}}{|2^{m'}B'|}
-\frac{\mathbf1_{B'}}{|B'|}\right\|_{H^1(\rn)}
+\left\|\frac{\mathbf1_{B'}}{|B'|}
-(\psi_{I'}^{\lambda'})^2\right\|_{H^1(\rn)}\notag.
\end{align}

We first estimate the first and last terms in \eqref{H1-pingfang}.
The difference $(\psi_I^\lambda)^2-\frac{\mathbf1_B}{|B|}$ vanishes outside $B$.
By (P1) and (P3), we obtain
$$\int_{\mathbb R^n}\lf((\psi_I^\lambda)^2-\frac{\mathbf1_B}{|B|}\r)\,dx=\|\psi_I^\lambda\|_2^2-1=0$$
and
$$\lf\|(\psi_I^\lambda)^2-\frac{\mathbf1_B}{|B|}\r\|_{L^{\infty}(\rn)}\leq \|\psi_I^\lambda\|^{2}_{L^{\infty}(\rn)}+|B|^{-1}
\leq C'|B|^{-1},$$
where $C'$ is independent of $I$ and $\lambda$. Thus $\lf((\psi_I^\lambda)^2-\frac{\mathbf1_B}{|B|}\r)/C'$ is a $(1,\,\infty,\,0)$-atom on $B$, and consequently $\left\|(\psi_I^\lambda)^2-\frac{\mathbf1_B}{|B|}\right\|_{H^1(\rn)}\ls 1$. Similarly, we deduce
$$\left\|\frac{\mathbf1_{B'}}{|B'|}
-(\psi_{I'}^{\lambda'})^2\right\|_{H^1(\rn)}\ls 1.$$
Therefore, we obtain
\begin{align}\label{I-1}
\left\|(\psi_I^\lambda)^2-\frac{\mathbf1_B}{|B|}\right\|_{H^1(\rn)}+\left\|\frac{\mathbf1_{B'}}{|B'|}
-(\psi_{I'}^{\lambda'})^2\right\|_{H^1(\rn)}\ls 1.
\end{align}

Next, we estimate the second and fourth terms in \eqref{H1-pingfang}.
By $|2B|=2^n|B|$, we have
$$\frac{\mathbf1_B}{|B|}-\frac{\mathbf1_{2B}}{|2B|}
=\frac{(2^n-1)\mathbf1_B-\mathbf1_{2B\setminus B}}{|2B|}.$$
Hence
$$\operatorname{supp}\lf(\frac{\mathbf1_B}{|B|}-\frac{\mathbf1_{2B}}{|2B|}\r)\subset \overline{2B},\quad
\int_{\mathbb R^n}\lf(\frac{\mathbf1_B}{|B|}-\frac{\mathbf1_{2B}}{|2B|}\r)\,dx=1-1=0$$
and
$$\lf\|\frac{\mathbf1_B}{|B|}-\frac{\mathbf1_{2B}}{|2B|}\r\|_{L^{\infty}(\rn)}=\frac{2^n-1}{|2B|},$$
where $\overline{2B}$ means the closure of $2B$.
By this, we see that $\lf(\frac{\mathbf1_B}{|B|}-\frac{\mathbf1_{2B}}{|2B|}\r)/(2^n-1)$ is a $(1,\,\infty,\,0)$-atom, hence
$$\lf\|\frac{\mathbf1_B}{|B|}-\frac{\mathbf1_{2B}}{|2B|}\r\|_{H^1(\rn)}\ls 1.$$
For every integer $i\in \lf\{0,\,1,\cdots,\,m-1\r\}$, we replace
$B$ in the above inequality with $2^i B$, thus we have
\begin{align}\label{m-1}
\left\|\frac{\mathbf1_B}{|B|}
      -\frac{\mathbf1_{2^mB}}{|2^mB|}\right\|_{H^1(\rn)}
\leq \sum_{i=0}^{m-1}
\left\|\frac{\mathbf1_{2^iB}}{|2^iB|}
      -\frac{\mathbf1_{2^{i+1}B}}{|2^{i+1}B|}\right\|_{H^1(\rn)}
\ls m.
\end{align}
The same argument for $B'$ gives $\left\|\frac{\mathbf1_{2^{m'}B'}}{|2^{m'}B'|}
-\frac{\mathbf1_{B'}}{|B'|}\right\|_{H^1(\rn)}\ls m'$. Combining this estimate with \eqref{m-1}, we obtain
\begin{align}\label{I-3-I-4}
\left\|\frac{\mathbf1_B}{|B|}
-\frac{\mathbf1_{2^mB}}{|2^mB|}\right\|_{H^1(\rn)}+
\left\|\frac{\mathbf1_{2^{m'}B'}}{|2^{m'}B'|}
-\frac{\mathbf1_{B'}}{|B'|}\right\|_{H^1(\rn)}\ls m+m'.
\end{align}

It remains to estimate the middle term. Taking \(C_0\geq 1\) in
\eqref{eq:R-wavelet-support}, by \eqref{m-m'-1}
we have
$$
 \xi\leq 2^m C_0\ell_I<2\xi,\quad
 \xi\leq 2^{m'} C_0\ell_{I'}<2\xi\quad\text{and}\quad |x_I-x_{I'}|\leq\xi.$$
Then $B(x_I,\xi)\subset2^mB=B(x_I,2^mC_0\ell_I)\subset B(x_I,3\xi)$. Moreover, for every
$x\in 2^{m'}B'=B(x_{I'},2^{m'}C_0\ell_{I'})$, it follows that
$$
 |x-x_I|\leq |x-x_{I'}|+|x_{I'}-x_I|<2\xi+\xi=3\xi,$$
so $B(x_{I'},\xi)\subset2^{m'}B'\subset B(x_I,3\xi)$ as well. Since both $2^mB$ and $2^{m'}B'$ have radius at
least $\xi$, we have
$$
 |2^mB|\geq 3^{-n}|B(x_I,3\xi)|
 \quad\text{and}\quad
 |2^{m'}B'|\geq 3^{-n}|B(x_I,3\xi)|.$$
Thus, we obtain
$$\frac{\mathbf1_{2^mB}}{|2^mB|}
    -\frac{\mathbf1_{2^{m'}B'}}{|2^{m'}B'|}$$
vanishes outside $B(x_I,3\xi)$,
$\int_{\rn}\lf(\frac{\mathbf1_{2^mB}}{|2^mB|}
    -\frac{\mathbf1_{2^{m'}B'}}{|2^{m'}B'|}\r)\,dx=1-1=0$
and
$$\lf\|\frac{\mathbf1_{2^mB}}{|2^mB|}
    -\frac{\mathbf1_{2^{m'}B'}}{|2^{m'}B'|}\r\|_{L^\infty(\rn)} \leq \frac{1}{|2^mB|}+\frac{1}{|2^{m'}B'|}
\leq \frac{2\cdot 3^n}{|B(x_I,3\xi)|}.$$
Hence $\lf(\frac{\mathbf1_{2^mB}}{|2^mB|}
    -\frac{\mathbf1_{2^{m'}B'}}{|2^{m'}B'|}\r)/(2\cdot 3^n)\) is a \((1,\infty,0)\)-atom on \(B(x_I,3\xi)$, and
consequently
$$\left\|\frac{\mathbf1_{2^mB}}{|2^mB|}
        -\frac{\mathbf1_{2^{m'}B'}}{|2^{m'}B'|}\right\|_{H^1(\rn)}\ls 1.$$
Combining this estimate with \eqref{I-1} and \eqref{I-3-I-4}
in the above decomposition yields
$$\big\|(\psi_I^\lambda)^2-(\psi_{I'}^{\lambda'})^2\big\|_{H^1(\rn)}
\ls 1+m+m'.$$

From \eqref{m-m'-1}, it follows that
$$m+m'
\leq 2+\log_2\frac{\xi^2}{C_0^2\ell_I\ell_{I'}}
\leq 2+2\log_2\frac{\xi}{C_0\min\{\ell_I,\ell_{I'}\}}\ls 1+\ln{\frac{\xi}{C_0\min\{\ell_I,\ell_{I'}\}}}.$$
Since $\ell_I=2^{-k}$, $\ell_{I'}=2^{-k'}$, $\xi=C_0\bigl(\max\{\ell_I,\,\ell_{I'}\}+|x_I-x_{I'}|\bigr)$ and $2^{|k-k'|}=\frac{\max\{2^{-k},\,2^{-k'}\}}{\min\{2^{-k},\,2^{-k'}\}}$, we have
$$
y:=\frac{\xi}{C_0\min\{\ell_I,\ell_{I'}\}}=
2^{|k-k'|}\lf(1+\frac{|x_I-x_{I'}|}{2^{|k-k'|}\min\{\ell_I,\ell_{I'}\}}\r)
=2^{|k-k'|}
\left(1+\frac{|x_I-x_{I'}|}{\max\{\ell_I,\ell_{I'}\}}\right)
\geq 1.$$
For the fixed $\sigma=\frac14\lf(1-n(1/i(\varphi)-1)\r)\in(0,1/4]$, it is easy to calculate that
$$h(y)=\frac{1+\ln y}{y^\sigma}\leq h(e^{1/\sigma-1})=\frac{1}{\sigma e^{1-\sigma}}.$$
Hence the preceding estimate gives
$$\big\|(\psi_I^\lambda)^2-(\psi_{I'}^{\lambda'})^2\big\|_{H^1(\rn)}
\ls 1+m+m'\ls 1+\ln y\ls y^\sigma.$$
Fix \(j\in\{1,\ldots,n\}\). By \(R_j^*=-R_j\) and
Lemma~\ref{Lemma-5.1}(iii), we have
$$
\big|\langle R_j\psi_I^\lambda,\psi_{I'}^{\lambda'}\rangle\big|
 =\big|\langle R_j\psi_{I'}^{\lambda'},\psi_I^\lambda\rangle\big|\ls \theta(I,I').$$
Combining the last two estimates, we obtain
\begin{align*}
\big|\langle R_j\psi_I^\lambda,\psi_{I'}^{\lambda'}\rangle\big|\,
  \big\|(\psi_I^\lambda)^2-(\psi_{I'}^{\lambda'})^2\big\|_{H^1(\rn)}
&\ls \theta(I,I')\,y^\sigma\\
&\approx 2^{-|k-k'|(n/2+2-\sigma)}
\left(1+\frac{|x_I-x_{I'}|}{\max\{\ell_I,\ell_{I'}\}}\right)^{-(n+4-\sigma)}\\
&\approx\theta_\sigma(I,I').
\end{align*}
This proves \eqref{lemma-5.2-1}, which completes the proof of Lemma \ref{lemma-5.2}.
\end{proof}

\begin{lemma}\label{lemma-5.3}
Let $\varphi: [0,\infty)\rightarrow [0,\infty)$ be a growth function satisfying $n/(n+1)<i(\varphi)\leq I(\varphi)=1$
and the wavelets be as in Lemma~\ref{Lemma-5.1}.
Suppose that
$\mathbf F=(F_1,\ldots,F_n)\in H^\varphi(\rn;\rn)\cap L^2(\rn;\rn)$ and
$\mathbf G=(G_1,\ldots,G_n)\in\mathrm{BMO}_\varphi(\rn;\rn)$ satisfy
$\mathrm{curl}\,\mathbf F=0$ in $(\cs'(\rn))^{n\times n}$ and
$\mathrm{div}\,\mathbf G=0$ in $\cs'(\rn)$. Set $f=-\sum_{k=1}^n R_k(F_k)$.
Then, for each $j\in\{1,\ldots,n\}$,
\begin{align*}
\lf\|S(R_j(f),G_j)+S(f,R_j(G_j))\r\|_{{H^1}(\rn)}
\ls\sum_{I'\in\mathcal{D}}\sum_{{\lambda}'\in E}
\left[\sum_{I\in\mathcal{D}}\sum_{\lambda\in E}\lf|\langle f,\psi_I^\lambda\rangle\r|
\theta_\sigma(I,I')\right]
\lf|\langle G_j,\psi_{I'}^{\lambda'}\rangle\r|,
\end{align*}
where $S=\Pi_4$ and $\theta_\sigma$ is defined in Lemma~\ref{lemma-5.2}.
\end{lemma}

\begin{proof}
By \eqref{eq:matrix-bound} and \cite[Theorems~3.8 and 3.10]{F-L2024},
the sum on the right-hand side of the asserted estimate is finite.
Since the Riesz matrix entries are bounded by a constant times
$\theta_\sigma(I,I')$ and $\|(\psi_I^\lambda)^2\|_{L^1(\rn)}=1$,
both expanded series converge absolutely in $L^1(\rn)$.
With $R_jG_j$ defined by duality, we may therefore rearrange the sums
and use $R_j^*=-R_j$, as in the proof of
\cite[Proposition~6.1, p.~240]{BGK12}, to obtain
\begin{align}\label{SR-1}
&S(R_j(f),G_j)+S(f,R_j(G_j))\\
&\quad=\sum_{\lambda\in E}\sum_{\lambda'\in E}
\sum_{I,I'\in\mathcal D}
\langle f,\psi_I^\lambda\rangle
\langle G_j,\psi_{I'}^{\lambda'}\rangle
\langle R_j(\psi_I^\lambda),\psi_{I'}^{\lambda'}\rangle
\lf((\psi_{I'}^{\lambda'})^2-(\psi_I^\lambda)^2\r).\notag
\end{align}
By \eqref{lemma-5.2-1}, the series of differences converges absolutely in $H^1(\rn)$.
Thus, we use the triangle inequality in $H^1(\rn)$ and \eqref{lemma-5.2-1} to derive that
\begin{align*}
&\|S(R_j(f),G_j)+S(f,R_j(G_j))\|_{{H^1}(\rn)}\\
&\quad\ls \sum_{\lambda\in E}\sum_{\lambda'\in E}
\sum_{I,I'\in\mathcal D}
\lf|\langle f,\psi_I^\lambda\rangle\r|
\lf|\langle G_j,\psi_{I'}^{\lambda'}\rangle\r|
\lf|\langle R_j(\psi_I^\lambda),\psi_{I'}^{\lambda'}\rangle\r|
\lf\|(\psi_{I'}^{\lambda'})^2-(\psi_I^\lambda)^2\r\|_{H^1(\rn)}\\
&\quad\ls \sum_{\lambda\in E}\sum_{\lambda'\in E}
\sum_{I,I'\in\mathcal D}
|\langle f,\psi_I^\lambda\rangle|
|\langle G_j,\psi_{I'}^{\lambda'}\rangle|
\theta_\sigma(I,\,I')\\
&\quad= \sum_{I'\in\mathcal{D}}\sum_{{\lambda}'\in E}
\left[\sum_{I\in\mathcal{D}}\sum_{\lambda\in E}\lf|\langle f,\psi_I^\lambda\rangle\r|
\theta_\sigma(I,\,I')\right]
\lf|\langle G_j,\psi_{I'}^{\lambda'}\rangle\r|,
\end{align*}
where the last equality follows from Tonelli's theorem. This completes the proof of Lemma \ref{lemma-5.3}.
\end{proof}

To state Lemma \ref{lem:matrix-bound} below and to prove Theorem \ref{curl-div-1},
we recall the following sequence spaces from \cite[Definition~3.5]{F-L2024}.

\begin{definition}\label{def4.6}
Let $\varphi: [0,\infty)\rightarrow [0,\infty)$ be an Orlicz function and $\mathcal{D}$ be the family of  dyadic cubes on $\mathbb{R}^{n}$.
\begin{enumerate}
  \item[\rm (i)]
  The sequence space $\dot f^{0}_{\varphi,2}(\mathbb{R}^{n})$  is defined by
\begin{align*}
{\dot f^{0}_{\varphi,2}(\mathbb{R}^{n})=}\left\{\{u_{I}\}_{I\in\cd}: \ \,\|\{u_{I}\}_{I\in\cd}\|_{\dot f^{0}_{\varphi,2}(\mathbb{R}^{n})}
=\left\|\left\{\sum_{I\in\mathcal{D}}|u_{I}|^{2}|I|^{-1}{\mathbf 1}_{I}\right\}^{1/2}\right\|_{L^{\varphi}(\rn)}<\infty\right\}.
\end{align*}
  \item[\rm (ii)] The sequence space $\bar{\mathfrak{L}}_{\varphi}(\rn)$  is defined by
\begin{align*}
{\bar{\mathfrak{L}}_{\varphi}(\rn)=}\left\{\{v_{I}\}_{I\in\cd}: \ \, \|\{v_{I}\}_{I\in\cd}\|_{\bar{\mathfrak{L}}_{\varphi}(\rn)}
=\sup_{J\in\mathcal{D}}\left\{\frac{|J|}{\|{\mathbf 1}_{J}\|^{2}_{L^{\varphi}(\rn)}}
\sum_{I\subset J}|v_{I}|^{2}\right\}^{1/2}<\infty\right\}.
\end{align*}
\end{enumerate}
\end{definition}

For arrays indexed by $(I,\lambda)$, both square sums also run over $\lambda\in E$, as in \cite[Remark~ 3.9]{F-L2024}.

\begin{lemma}\label{lem:matrix-bound}
Let $\varphi: [0,\infty)\rightarrow [0,\infty)$ be a growth function satisfying $n/(n+1)<i(\varphi)\leq I(\varphi)=1$ and the wavelets be as in Lemma~\ref{Lemma-5.1}.
If $f\in H^\varphi(\rn)$, then
\begin{align}\label{eq:matrix-bound}
\left\|\left\{\sum_{I\in\mathcal D}\sum_{\lambda\in E}
\left|\langle f, \psi_I^\lambda\rangle\right|
\theta_\sigma(I,I')
\right\}_{I'\in\mathcal D,\lambda'\in E}
\right\|_{\dot f_{\varphi,2}^{\,0}(\mathbb R^n)}
\ls\left\|\left\{
\langle f,\psi_I^\lambda\rangle\right\}_{I\in\mathcal D,\lambda\in E}
\right\|_{\dot f_{\varphi,2}^{\,0}(\mathbb R^n)},
\end{align}
where $\sigma=\frac14\lf(1-n(1/i(\varphi)-1)\r)$ and $\theta_\sigma(I,I')$ is as in \eqref{theata-1}.
\end{lemma}

\begin{proof}
Set $\kappa=n(1/i(\varphi)-1)$. The hypothesis on $i(\varphi)$ gives $0\leq\kappa<1$.
Let $\varepsilon=2\kappa+\sigma$. In \cite[Definition~5.1 and Theorem~5.2]{YangYuanZhuo},
take $s=\tau=0$, $q=2$, $\varphi_1(x,t)=t$, and $\varphi_2(x,t)=\varphi(t)$.
Since $\varphi_2$ is independent of $x$, its Muckenhoupt and reverse H\"older indices
are $q(\varphi_2)=1$ and $\delta(\varphi_2)=\infty$, respectively. Thus $J=n/i(\varphi)=n+\kappa$.
The choices of $\sigma$ and $\varepsilon$ give
$$
\varepsilon>2\kappa,\quad
2-\sigma>\kappa+\varepsilon/2\quad\text{and}\quad
4-\sigma>\kappa+\varepsilon.
$$
The last two inequalities bound the scale and spatial factors, respectively, in
\cite[Definition~5.1]{YangYuanZhuo}. Hence the matrix
$\{\theta_\sigma(I,I')\}_{I,I'\in\mathcal D}$ is $\varepsilon$-almost diagonal.
The first inequality ensures that \cite[Theorem~5.2]{YangYuanZhuo} applies.
For each fixed wavelet type the resulting sequence quasi-norm is equivalent to
the single-type version of $\dot f_{\varphi,2}^{\,0}(\rn)$.
Apply the matrix bound to the absolute values of the coefficients for each input type $\lambda$.
Summing over the finite set $E$ and repeating the resulting sequence for each output type $\lambda'$
gives \eqref{eq:matrix-bound} by the quasi-triangle inequality.
\end{proof}

\begin{proof}[\bf{Proof of Theorem~\ref{curl-div-1}}]
Following the proof of \cite[Theorem~4.1]{F-L2024}, set $f=-\sum_{k=1}^n R_k(F_k)$.
The $L^2$ boundedness of the Riesz transforms and their boundedness on $H^\varphi(\rn)$
\cite[Corollary~4.1.15]{YLK} give $f\in H^\varphi(\rn)\cap L^2(\rn)$ and
$$\|f\|_{H^\varphi(\rn)}\ls\sum_{k=1}^{n}\|R_k(F_k)\|_{H^\varphi(\rn)}\ls\sum_{k=1}^{n}\|F_k\|_{H^\varphi(\rn)}\ls\|\mathbf F\|_{H^\varphi(\rn;\mathbb R^n)}.$$
Since $\mathrm{curl}\,\mathbf F=0$, the Fourier multiplier
formula gives $F_j=R_j(f)$ for each $j$.
Moreover, as in the proof of \cite[Theorem~4.1]{F-L2024}, $\operatorname{div}G=0$
implies that $\sum_{j=1}^n R_j(G_j)=0$ modulo constants. Thus
$\sum_{j=1}^n S(f,R_j(G_j))=0$, since $S$ annihilates
constants in its second variable.
Using the distributional product and the operators $S,T$ in \eqref{S-1} and \eqref{T-1}, write
\begin{align*}
\mathbf F\cdot\mathbf G
&=\sum_{j=1}^n F_j\times G_j
 =\sum_{j=1}^n S(F_j,G_j)+\sum_{j=1}^n T(F_j,G_j)\\
&=:\mathrm A(\mathbf F,\mathbf G)+\mathrm B(\mathbf F,\mathbf G).
\end{align*}
Here, the distributional product coincides exactly with the pointwise product. Indeed, $G_j\in L^2_{\rm loc}(\rn)$ by Lemma~\ref{J-N-1},
and finite wavelet truncations of $F_j$ converge in both $L^2(\rn)$ and $H^\varphi(\rn)$. Applying Theorem~\ref{theorem-Phi-1}, we see that
$$\|\mathrm B(\mathbf F,\, \mathbf G)\|_{H^\Phi(\rn)}
\ls \|\mathbf F\|_{H^\varphi(\rn;\mathbb R^n)}\|\mathbf G\|_{\mathrm{BMO}_\varphi^+(\rn;\mathbb R^n)}.$$
By $F_j=R_j(f)$ and $\sum_{j=1}^n S(f,R_j(G_j))=0$, we derive that
$$\mathrm A(\mathbf F,\,\mathbf G)
=\sum_{j=1}^n
\bigl[S(R_j(f),\, G_j)+S(f,\, R_j(G_j))\bigr].$$
From Lemma \ref{lemma-5.3}, it follows that
\begin{align*}
&\|S(R_j(f),G_j)+S(f,R_j(G_j))\|_{{H^1}(\rn)}\\
&\quad\ls \sum_{I'\in\mathcal{D}}\sum_{{\lambda}'\in E}
\left[\sum_{I\in\mathcal{D}}\sum_{\lambda\in E}\lf|\langle f,\psi_I^\lambda\rangle\r|
\theta_\sigma(I,\,I')\right]
\lf|\langle G_j,\psi_{I'}^{\lambda'}\rangle\r|,
\end{align*}
where $\theta_\sigma(I,\,I')$ is as in Lemma~\ref{lemma-5.2}. We use
the sequence pairing in \cite[Theorem~3.8 and Remark~3.9]{F-L2024}
and Lemma~\ref{lem:matrix-bound} to obtain that
\begin{align*}
&\left\|S(R_{j}(f), G_{j})+S(f,\, R_{j}(G_{j}))\right\|_{H^{1}(\mathbb{R}^{n})}\\
&\quad\ls\left\|\left\{\sum_{I\in\mathcal{D}}\sum_{\lambda\in E}\left|\langle f, \psi^{\lambda}_{I}\rangle\right|
\theta_{\sigma}(I, I')\right\}_{I'\in\mathcal{D},\lambda'\in E}\right\|_{\dot f^{0}_{\varphi,2}(\mathbb{R}^{n})}
\left\|\left\{\langle G_{j}, \psi^{\lambda'}_{I'}\rangle\right\}_{I'\in\mathcal{D},\lambda'\in E}
\right\|_{\bar{\mathfrak{L}}_{\varphi}(\rn)}\\
&\quad\ls \left\|\left\{
\langle f,\psi_I^\lambda\rangle\right\}_{I\in\mathcal D,\lambda\in E}
\right\|_{\dot f_{\varphi,2}^{\,0}(\mathbb R^n)}\left\|\left\{\langle G_{j}, \psi^{\lambda'}_{I'}\rangle\right\}_{I'\in\mathcal{D},\lambda'\in E}
\right\|_{\bar{\mathfrak{L}}_{\varphi}(\rn)}\\
&\quad\ls\|\mathbf{F}\|_{H^{\varphi}(\mathbb{R}^{n};\, \mathbb{R}^{n})}
\left\|\mathbf{G}\right\|_{\mathrm{BMO}_{\varphi}(\mathbb{R}^{n};\, \mathbb{R}^{n})}\\
&\quad\ls \|\mathbf{F}\|_{H^{\varphi}(\mathbb{R}^{n};\, \mathbb{R}^{n})}
\left\|\mathbf{G}\right\|_{\mathrm{BMO}^{+}_{\varphi}(\mathbb{R}^{n};\, \mathbb{R}^{n})},
\end{align*}
where the penultimate inequality uses \cite[Lemma~3.3(a) and Theorem~3.10]{F-L2024} and  $\|f\|_{H^\varphi(\rn)}\ls \|\mathbf F\|_{H^\varphi(\rn;\mathbb R^n)}$.
By the continuous embedding $H^1(\rn)\hookrightarrow H^\Phi(\rn)$ from \cite[Lemma~3.12]{F-L2024}, we conclude that
\begin{align*}
\|\mathrm A(\mathbf F,\mathbf G)\|_{H^\Phi(\rn)}
&\lesssim \|\mathrm A(\mathbf F,\mathbf G)\|_{H^1(\rn)}\\
&\leq \sum_{j=1}^n
\|S(R_j(f),G_j)+S(f,R_j(G_j))\|_{H^1(\rn)}\\
&\lesssim
\|\mathbf F\|_{H^\varphi(\rn;\mathbb R^n)}
\|\mathbf G\|_{{\mathrm{BMO}^{+}_{\varphi}(\mathbb{R}^{n};\, \mathbb{R}^{n})}}.
\end{align*}
Combining the estimates for $\mathrm A(\mathbf F,\mathbf G)$ and $\mathrm B(\mathbf F,\mathbf G)$
with the quasi-triangle inequality in $H^\Phi(\rn)$, we complete the proof of Theorem~\ref{curl-div-1}.
\end{proof}

\medskip

\noindent{\bf Author Contributions}.
Zixing Zhuang completed the derivation of all main theorems, drafted the initial version of the manuscript, and conducted the final proofreading work. Chenglong Fang proposed the core research problem of this paper, contributed several critical technical ideas for the proof of the main result, and was fully involved in the entire process of derivation verification, manuscript inspection, and submission.

\medskip

\noindent{\bf Statements and Declarations}. The authors assert that there is no existence of any financial or non-financial conflicts of interest pertaining to the publication of this paper. The authors also declare that this paper has no associated data.

\end{document}